\documentclass[12pt,oneside,a4paper]{amsart}
\usepackage{url}

\usepackage{graphicx}
\usepackage{subcaption}

\usepackage{a4}
\usepackage{amssymb}
\usepackage{amsbsy}
\usepackage{amsmath}
\usepackage{amstext}
\usepackage{amsopn}
\usepackage{amsthm}
\usepackage{mathtools}

\newtheorem{thm}{Theorem}[section]

\newtheorem{lem}[thm]{Lemma}

\newtheorem{cor}[thm]{Corollary}
\theoremstyle{definition}
\newtheorem{exa}[thm]{Example}
\newtheorem{de}[thm]{Definition}

\newtheoremstyle{uebstyle}{}{}{\footnotesize}{}{\normalsize\scshape}{}{\newline}{}
\theoremstyle{uebstyle}
\newtheorem{uebungen}[thm]{\"Ubungsaufgaben}
\newtheorem{loesungen}[thm]{L\"osungen zu \"Ubungsaufgaben}
\numberwithin{equation}{section}

\newcommand{\mycomment}[1]{}

\newcommand{\ob}[1]{\mathbb{#1}}
\newcommand{\gb}[1]{#1}
\DeclareMathAlphabet{\mathsc}{OT1}{cmr}{m}{sc}
\DeclareMathAlphabet{\mathbfsl}{OT1}{cmr}{bx}{it}
\newcommand{\vb}[1]{\mathbfsl{#1}}

\newcommand{\N}{\mathbb{ N}}

\newcommand{\Q}{\mathbb{ Q}}

\newcommand{\ul}[1]{\underline{#1}}

\newcommand{\sumd}[2]{\sum_{{\scriptscriptstyle
                             \begin{array}{c}
                               \scriptstyle #1 \\[-1.5mm] \scriptstyle #2
                             \end{array}}}}

\newcommand{\LT}{\mathsc{Lt}}

\newcommand{\LM}{\mathsc{Lm}}

\newcommand{\LC}{\mathsc{Lc}}

\newcommand{\mo}[1]{\preceq_{#1}}
\newcommand{\smo}[1]{\prec_{#1}}

\renewcommand{\div}{\sqsubseteq}

\newcommand{\lex}{\text{lex}}

\newcommand{\NON}{\N_0^n}
\newcommand{\NOM}{\N_0^m}
\newcommand{\NOZ}{\N_0^2}

\newcommand{\Mon}{\operatorname{Mon}}

\newcommand{\kxn}{\ob{K}[x_1,\ldots,x_n]}

\newcommand{\kn}{\ob{K}^n}
\newcommand{\kk}{\ob{K}}
\newcommand{\kt}{\ob{K}^2}
\newcommand{\kvx}{\ob{K}[\vb{x}]}

\newcommand{\mono}[1]{\vb{x}^{\gb{#1}}}
\newcommand{\monoy}[1]{\vb{y}^{\gb{#1}}}

\newcommand{\lcm}{\operatorname{lcm}}

\newcommand{\V}{\mathbb{V}}
\newcommand{\I}{\mathbb{I}}

\newcommand{\epsi}{\varepsilon}

\newcommand{\cofil}[2]{\Delta_{#1} (#2)}

\newcommand{\fil}[2]{#2\,{\uparrow_{\!#1}}}
\newcommand{\ohne}{\setminus}
\newcommand{\union}{\,\cup\,}
\newcommand{\proj}[2]{\pi_{#1}}
\newcommand{\conn}[2]{\longleftrightarrow_{(#1,\, #2)}}
\newcommand{\sca}[2]{\langle #1 \mid #2 \rangle}
\newcommand{\Init}{\operatorname{in}}
\newcommand{\gr}{Gr\"obner-rigid}

\renewcommand{\emptyset}{\varnothing}
\subjclass[2020]{Primary 13P10; Secondary 13P15, 14Qxx}
\keywords{Gröbner bases, initial ideals, universal Gröbner bases,
finite point sets, vanishing ideals, Cartesian staircases}
\date{\today}
\usepackage[colorlinks=true,linkcolor=blue,filecolor=blue,
            citecolor=blue,urlcolor=blue]{hyperref}

\begin{document}

\bibliographystyle{alphaurl}

\title{Finite Point Sets with Invariant Gr\"obner Staircases}

\author{Erhard Aichinger}
\address{Erhard Aichinger,
Institute for Algebra,
Johannes Kepler University Linz,
4040 Linz,
Austria}
\email{\tt erhard@algebra.uni-linz.ac.at}

\author{Niklas Hauser}
\address{Niklas Hauser,
Institute for Algebra,
Johannes Kepler University Linz,
4040 Linz,
Austria}
\email{\tt niklash@algebra.uni-linz.ac.at}
\thanks{The second author listed was supported by the FFG programme
  \emph{Praktikum f\"ur Sch\"uler:innen 2026} of the
  Austrian Research Promotion Agency (\"Osterreichische Forschungsf\"orderungsgesellschaft)
  FFG}
\begin{abstract}
  We seek to characterize those finite subsets $P$ of $\ob{K}^n$ ($\ob{K}$
  a field) whose vanishing ideal $\I(P)$ has the same initial
  ideal $\Init_{\mo{}} (\I(P))$ for all monomial orderings $\mo{}$.
  This happens if and only if $\I(P)$ has a Gr\"obner basis
  in which every polynomial has a dominating monomial, i.e., a monomial
  that is a multiple of all other monomials.
  We obtain a geometric characterization of these subsets in $\kt$.
  For $n > 2$, we establish a geometric condition that is sufficient for
  this property.
  \end{abstract}

\maketitle

\section{Introduction}

A fact underlying Alon's Combinatorial Nullstellensatz is
that for each finite nonempty grid $A = \bigtimes_{i=1}^n A_i
\subseteq \kn$ ($\kk$ a field),
the polynomials $g_i := \prod_{\xi \in A_i} (x_i - \xi)$ form a
reduced Gr\"obner
basis of the vanishing ideal $\I(A)$ with respect to every admissible
monomial ordering (cf. \cite[Theorem~1.1]{Al:CN}).
Therefore, for every admissible monomial ordering $\mo{}$,
the \emph{initial ideal} $\Init_{\mo{}}(\I(A))$, which
is defined as the ideal generated by all leading monomials of polynomials
in $\I(A)$, is equal to
$\langle x_i^{|A_i|} \mid i \in \{ 1,\ldots,n \} \rangle$.  
In \cite{Cl:ATCW}, P.\ Clark asks for a description of subsets $A$ of
$\kn$ for which the vanishing ideal
\(
 \I(A):=\{f\in\kxn\mid f(\vb{a})=0\text{ for all }\vb{a}\in A\}
 \)
 has a finite subset $G$ that is a reduced Gr\"obner basis
 for every admissible ordering of monomials.
 In this note, we investigate
 a (by Corollary~\ref{cor:gr2}) stronger property: we ask when
 the set of leading monomials of polynomials in
 $\I(A)$ does not depend on the
 choice of the monomial ordering. This motivates the following definition.
 \begin{de}
   Let $\kk$ be a field.
   An ideal $I\subseteq\kxn$ is \emph{Gr\"obner-rigid} if
  \(
     \Init_{\mo{a}}(I)=\Init_{\mo{b}}(I)
   \)
   for all admissible monomial orderings $\mo{a}$ and $\mo{b}$.
A subset $A\subseteq\kn$ is \emph{Gr\"obner-rigid} if
$\I(A)$ is Gr\"obner-rigid.
 \end{de}
 
Theorem~\ref{thm:rigid-dominating} gives a characterization of
Gr\"obner-rigid ideals in terms of their Gr\"obner bases.
We will see that each Cartesian staircase is Gr\"obner-rigid
(Theorem~\ref{thm:scgr}). Every finite Gr\"obner-rigid subset
of $\kt$ is a Cartesian staircase (Theorem~\ref{thm:k2}),
but for $n \ge 3$, there exist Gr\"obner-rigid subsets
of $\kn$ that are not Cartesian staircases (Example~\ref{exa:noncart}).
We describe when the union of two
finite grids is Gr\"obner-rigid (Theorem~\ref{thm:uniongr}).
Furthermore, the complement of a finite \gr{} subset with respect to a grid
is \gr{} (Theorem~\ref{thm:complement}), and a finite set
is \gr{} if 
the union of every pair of its maximal subgrids is \gr{}.
Example~\ref{exa:noconv} shows that for $n \ge 6$, the converse does not
hold.

\section{Preliminaries on Gr\"obner bases}
We use $\N$ for the set of positive integers, $\N_0 := \N \union \{0\}$,
and for $n \in \N_0$, $\ul{n} := \{x \in \N \mid x \le n\}$.
Throughout the paper, $\kk$ will be a field.
We write $A \subset B$ for proper set inclusion, i.e.,
for $A \subseteq B$ and $A \neq B$.
Let us now recall some definitions from Gr\"obner basis theory
(cf., e.g., \cite{BW:GB, AL:AITG, BK:GB, Ai:SGBA}). A
key ingredient is the ordering
of monomials: for $\mu = (\mu_1, \ldots, \mu_n) \in \NON$, we write
$\mono{\mu}$ for the monomial $x_1^{\mu_1}\cdots x_n^{\mu_n}$.
For $\mu, \nu$ in $\NON$, we write $\mu \div \nu$ if
$\mu_i \le \nu_i$ for all $i \in \ul{n}$, which is equivalent to
$\mono{\mu} \mid \mono{\nu}$.
A linear order $\mo{}$ on $\{\mono{\mu} \mid \mu \in \NON \}$
is an \emph{admissible monomial ordering} if
$\mono{\mu} \mid \mono{\nu}$ implies $\mono{\mu} \mo{} \mono{\nu}$
and $\mono{\mu} \mo{} \mono{\nu}$ implies
$\mono{\mu + \gamma} \mo{} \mono{\nu + \gamma}$ for all
$\mu,\nu,\gamma \in \NON$.
An example is the lexicographic order $\mo{\lex(x_n \smo{} \cdots \smo{} x_1)}$.
In this order, we have $\mono{\alpha} \smo{\lex(x_n \smo{} \cdots \smo{} x_1)}
   \mono{\beta}$ 
if there is $i \in \ul{n}$ with $\alpha_1 = \beta_1, \ldots, \alpha_{i-1} = \beta_{i-1}$
and $\alpha_i < \beta_i$.

We denote the leading monomial
of a polynomial $p \neq 0$ by $\LM_{\mo{}} (p)$, or simply
by $\LM (p)$ when the ordering is clear from the context;
the leading term of $p$ is denoted by $\LT_{\mo{}} (p)$. For example,
for every admissible ordering $\mo{}$, $\LT_{\mo{}} (3 x_1 x_2 + x_1 + x_2) =
3 x_1 x_2$
and $\LM_{\mo{}} (3 x_1 x_2 + x_1 + x_2) = x_1  x_2$. 
The set of monomials contained in a polynomial $f$ is denoted
by $\Mon (f)$. For example,
$\Mon (-x_1^3 x_2 + 5 x_2^7 + 6) = \{x_1^3 x_2, x_2^7, 1 \}$.
We define leading monomials and leading terms only for nonzero
polynomials and set $\Mon(0):=\varnothing$.
For a subset $G$ of $\kxn$ and an admissible monomial ordering
$\mo{}$, we define two subsets of
$\{\mono{\alpha} \mid \alpha \in \NON \}$:
\[
   \begin{array}{rcl}
    \fil{\mo{}}{G} & := & \{ \mono{\alpha} \mid \alpha \in \NON \text{ and } \exists g \in G \setminus \{0\} : \LM_{\mo{}} (g) \text{ divides }
    \mono{\alpha} \}, \\
    \cofil{\mo{}}{G} & := & \{\mono{\alpha} \mid \alpha \in \NON\} \ohne
    (\fil{\mo{}}{G}) = \\ &  &
    \{ \mono{\alpha} \mid \alpha \in \NON \text{ and }\text{there is no } g \in G \setminus \{0\} \text{
        such that } \LM_{\mo{}} (g) \text{ divides } \mono{\alpha} \}.
   \end{array}
   \]
   Let $I$ be an ideal of $\kxn$.
   A finite subset $G$ of $I \setminus \{0\}$ is a
   \emph{Gr\"obner basis} of $I$ with respect to
   $\mo{}$ if for every $f \in I \setminus \{0\}$, there is a $g \in G$
   such that $\LM_{\mo{}}(g) \mid \LM_{\mo{}}(f)$; this is equivalent to
   $\fil{\mo{}}{I} \subseteq \fil{\mo{}}{G}$ and to
   $\cofil{\mo{}}{G} \subseteq \cofil{\mo{}}{I}$.
   For all subsets $G$ of $I$, we have $\fil{\mo{}}{G} \subseteq \fil{\mo{}}{I}$
   and 
   $\cofil{\mo{}}{I} \subseteq \cofil{\mo{}}{G}$.
   Hence if $G$ is a Gr\"obner basis of $I$, then $\cofil{\mo{}}{G} = \cofil{\mo{}}{I}$,
   and $\cofil{\mo{}}{G}$ is called the 
   \emph{Gr\"obner staircase} or \emph{the set of standard monomials}
   of $I$ with respect to $\mo{}$.
   The \emph{initial ideal} $\Init_{\mo{}} (I)$ of $I$
   is the ideal generated by $\{\LM_{\mo{}} (f) \mid f \in I \setminus \{0\}\}$.
   An easy but important observation is that for every
   $\gamma \in \NON$, $\mono{\gamma} \in \Init_{\mo{}} (I)$
   holds if and only if there is $f \in I \setminus \{0\}$ with $\LM (f) = \mono{\gamma}$.
   The nontrivial part is the ``only if''-statement: from the definition
   we only  get $g \in I \setminus \{0\}$ with $\LM(g) \mid \mono{\gamma}$. But
   when $g \in I$, then also $f := \frac{\mono{\gamma}}{\LM(g)} g \in I$,
   and now $\LM(f) = \mono{\gamma}$. 
   A Gr\"obner basis is \emph{reduced} if all polynomials
   in $G$ are monic, i.e., have leading coefficient $1$, and 
   there are no $f,g \in G$ such that $f \neq g$ and 
   $\LM_{\mo{}}(f)$ divides a monomial of $g$.
   $G$ is a \emph{universal Gr\"obner basis} of $I$ if it
   is a Gr\"obner basis of $I$ with respect to every admissible monomial
   ordering.
 For $f \in \kxn$,
 a monomial $\mono{\mu} \in \Mon (f)$ is a \emph{dominating monomial}
 in $f$ if $\nu \div \mu$ for all $\mono{\nu} \in \Mon (f)$.
 We note that $f$ has a dominating monomial if and only if
 $f$ is $(0,\ldots,0)$-lacunary in the sense of \cite[Definition~3.1]{ASZ:SAPN}.
 We can describe \gr{} ideals by the existence of dominating
 monomials.
\begin{thm} \label{thm:rigid-dominating}
  Let $\kk$ be a field,
  let $I$ be an ideal of $\kxn$, let $\mo{a}$ be an admissible monomial
  ordering, and let $G$ be the reduced Gr\"obner basis of $I$ with
  respect to $\mo{a}$. Then the following are equivalent:
\begin{enumerate}
 \item \label{it:rd1}  $I$ is \gr, i.e.,
 \(
  \Init_{\mo{b}}(I)=\Init_{\mo{c}}(I)
 \)
 for all admissible monomial orderings $\mo{b}$ and~$\mo{c}$.
\item \label{it:rd2}
  Every $g \in G$ has a dominating monomial.
\item \label{it:rd3}
  There exists an admissible monomial ordering $\mo{d}$ and
   a Gr\"obner basis $H$ for $I$ with respect to $\mo{d}$
  such that every $g \in H$ has a dominating monomial.
\end{enumerate}
\end{thm}

\begin{proof}
\eqref{it:rd1}$\Rightarrow$\eqref{it:rd2}:
We assume that $I$ is \gr. Let $g\in G$,
and let $\mono{\mu} := \LM_{\mo{a}} (g)$.
Seeking a contradiction, we suppose that $g$ contains a monomial
$\mono{\nu}$ with $\mono{\nu} \nmid \mono{\mu}$.
Then there is
$i\in\ul{n}$ such that
\(
 \nu_i > \mu_i.
\)
We choose a lexicographic ordering $\mo{e}$ in which $x_i$ is the first
variable. Then
\(
  \mono{\mu} \smo{e} \mono{\nu},
\)
and therefore
\begin{equation} \label{eq:ldiff}
   \mono{\mu} \neq \LM_{\mo{e}}(g).
\end{equation}
 From $g \in I$, we obtain 
\(
\LM_{\mo{e}}(g)\in \Init_{\mo{e}}(I),
 \)
 and thus by {\gr}ity $\LM_{\mo{e}} (g) \in \Init_{\mo{a}} (I)$.
 Since $G$ is a Gr\"obner basis of $I$ with respect to $\mo{a}$,
 we therefore have an $h \in G$ such that
 \begin{equation} \label{eq:hagc}
   \LM_{\mo{a}} (h) \mid \LM_{\mo{e}} (g).
 \end{equation}
 The fact that $G$ is reduced
 tells that
 the only element
 in
 \[ 
  R = \{ (h', \mu') \mid h' \in G, \mu' \in \Mon (h'),
     \LM_{\mo{a}} (h) \mid \mono{\mu'} \}
 \]
  is $(h, \LM_{\mo{a}} (h))$.
  By~\eqref{eq:hagc}, we have $(g, \LM_{\mo{e}} (g)) \in R$.
  Therefore
 $g=h$ and $\LM_{\mo{e}} (g) = \LM_{\mo{a}} (h)$, and thus
 $\mono{\mu} = \LM_{\mo{a}} (g) = \LM_{\mo{a}} (h) = \LM_{\mo{e}} (g)$,
 contradicting~\eqref{eq:ldiff}.
 This contradiction proves that $\mono{\mu}$ is a dominating monomial
 of~$g$.

 \eqref{it:rd2}$\Rightarrow$\eqref{it:rd3}:
 Take $H := G$ and let $\mo{d}$ be the order $\mo{a}$.
 
 \eqref{it:rd3}$\Rightarrow$\eqref{it:rd1}:
 Let $H$ be a 
 Gr\"obner basis with respect to $\mo{d}$
 such that every $g \in H$ has a dominating monomial;
 this monomial must be $\LM_{\mo{d}} (g)$.
 Let $\mo{b}$ be an admissible monomial ordering.
 We first prove $\Init_{\mo{d}} (I) \subseteq \Init_{\mo{b}} (I)$.
 To this end, let $f \in I \setminus \{0\}$. We now show that
 \begin{equation} \label{eq:afib}
   \LM_{\mo{d}} (f) \in \Init_{\mo{b}} (I).
 \end{equation}
 Let $g \in H$ be such that
 $\LM_{\mo{d}}(g) \mid \LM_{\mo{d}} (f)$. Since $\LM_{\mo{d}} (g)$ is
 a dominating monomial of $g$, we have $\LM_{\mo{d}} (g) = \LM_{\mo{b}} (g)$.
 From $g \in I$ and $\LM_{\mo{b}} (g) \mid \LM_{\mo{d}} (f)$,
 we obtain~\eqref{eq:afib}.
 
 For proving $\Init_{\mo{b}} (I) \subseteq \Init_{\mo{d}} (I)$,
 let $f \in I \setminus \{0\}$, let $\mono{\alpha} := \LM_{\mo{b}} (f)$ and suppose, for a contradiction, that
 $\mono{\alpha} \not\in \Init_{\mo{d}} (I)$. Let $s := |H|$, let
 $H = \{g_1, \ldots, g_s\}$ and let
 \[
 f = \sum_{i=1}^s h_i g_i + r
 \]
 be a standard expression of $f$ by $H$ with respect to $\mo{d}$;
 this means that for all $i \in \ul{s}$ with $h_i g_i \neq 0$, we have
 $\LM_{\mo{d}} (h_i g_i)  \mo{d} \LM_{\mo{d}} (f)$ and that
 there are no $h \in H$ and $\mono{\gamma} \in \Mon (r)$ with
 $\LM_{\mo{d}} (h) \mid \mono{\gamma}$ (cf. \cite[Section 15.3]{Ei:CA}).
 Since $f \in I$ and $H$ is a Gr\"obner basis with respect to $\mo{d}$,
 we have $r=0$.
 Next, we show that the monomial $\mono{\alpha}$ cannot disappear during the
 division process and must therefore be contained in $r$. A formal way to do this
 is showing that the monomial $\mono{\alpha}$ is a $(H, \lambda)$-stable
 monomial in $f$ with respect to $\mo{d}$ in the sense of \cite[Definition~4.3]{ASZ:SAPN}, where
 $\lambda = (0,\ldots, 0)$. Since each $g \in H$ has a dominating monomial,
 we observe that $H$ is $\lambda$-lacunary as defined in \cite[Definition~3.1]{ASZ:SAPN}.
 Condition~(1) of \cite[Definition~4.3]{ASZ:SAPN} is satisfied because
 the monomial $\mono{\alpha}$ appears in $f$. Since
 $\mono{\alpha} \notin \Init_{\mo{d}} (I)$,
 there is no $g \in H$ with
 $\LM_{\mo{d}} (g) \mid \mono{\alpha}$, and hence Condition~(2) of
 \cite[Definition~4.3]{ASZ:SAPN} holds.
 It remains to show Condition~(3), which claims that $f$
 contains no $(H,\lambda, \alpha)$-shading monomial. Suppose
 that $f$ contains the $(H, \lambda, \alpha)$-shading monomial
 $\mono{\gamma}$.  Then by \cite[Definition~4.2]{ASZ:SAPN}
 we have $\mono{\alpha} \mid \mono{\gamma}$ and $\alpha \neq \gamma$.
 But then $\mono{\alpha}$ cannot be the leading monomial
 of $f$ with respect to any admissible ordering, and thus
 $\mono{\alpha} \neq \LM_{\mo{b}} (f)$, a contradiction.
 Hence $\mono{\alpha}$ is a $(H, \lambda)$-stable monomial of $f$.
 Applying~\cite[Theorem~4.5]{ASZ:SAPN}, we obtain that $r$ contains
 the monomial $\mono{\alpha}$, contradicting $r = 0$. 
 This contradiction proves that
 $\mono{\alpha} \in \Init_{\mo{d}} (I)$.

 Altogether, we have $\Init_{\mo{d}} (I) = \Init_{\mo{b}} (I)$,
 completing the proof of \eqref{it:rd3}$\Rightarrow$\eqref{it:rd1}.

\end{proof}

We recall that a Gr\"obner basis $G$ with respect to $\mo{}$ is
called \emph{minimal} if
there are no $g,h \in G$ with $g \neq h$ and $\LM_{\mo{}}(g) \mid \LM_{\mo{}}(h)$.
\begin{cor} \label{cor:gr}
    Let $\kk$ be a field,
  let $I$ be an ideal of $\kxn$, let $\mo{a}, \mo{b}$ be admissible monomial
  orderings, and let $G$ be a Gr\"obner basis of $I$ with
  respect to $\mo{a}$. We assume that every $g \in G$  has
  a dominating monomial. Then we have:
   \begin{enumerate}
   \item \label{it:co1}  $G$ is a Gr\"obner basis of $I$ with respect to $\mo{b}$.
   \item \label{it:co2} If $G$ is minimal, i.e., if there are no $g,h \in G$ with
     $g \neq h$ and $\LM_{\mo{a}}(g) \mid \LM_{\mo{a}} (h)$, and every $g \in G$
     is monic,
     then $G$ is a reduced Gr\"obner basis with respect to $\mo{b}$.
    \end{enumerate}     
\end{cor}

\begin{proof}
  \eqref{it:co1}
  Every $g \in G$ has a dominating monomial and therefore satisfies
  $\LM_{\mo{b}} (g) = \LM_{\mo{a}} (g)$.
  Hence $\langle \LM_{\mo{b}} (g) \mid g \in G \rangle
  = \langle \LM_{\mo{a}} (g) \mid g \in G \rangle$, which is
  equal to $\Init_{\mo{a}} (I)$ because $G$ is a
  Gr\"obner basis
  with respect to $\mo{a}$.
  From the implication~\eqref{it:rd3}$\Rightarrow$\eqref{it:rd1} of
  Theorem~\ref{thm:rigid-dominating}, we obtain
    $\Init_{\mo{a}} (I) =  \Init_{\mo{b}} (I)$.
   Hence $\langle  \LM_{\mo{b}} (g) \mid g \in G  \rangle = 
  \Init_{\mo{b}} (I)$ and therefore
  $G$ is a Gr\"obner basis
 for $I$ with respect to~$\mo{b}$.

  \eqref{it:co2}
  Supposing that
 $G$ is not reduced with respect to $\mo{b}$, there are
 $g,h \in G$ such that $g \neq h$ and $\LM_{\mo{b}} (g)$ divides a
  monomial $\mono{\gamma}$ in $h$.
  Since $g$ and $h$ have dominating monomials,
  we have $\LM_{\mo{a}} (g) = \LM_{\mo{b}} (g)$ and
  $\mono{\gamma} \mid \LM_{\mo{a}} (h)$.
   Thus 
 $\LM_{\mo{a}} (g) = \LM_{\mo{b}} (g) \mid \mono{\gamma} \mid \LM_{\mo{a}} (h)$.
 Since $G$ is a minimal Gr\"obner basis with respect to $\mo{a}$,
 we obtain $g=h$, a contradiction. Thus $G$ is reduced with respect to
 $\mo{b}$.
\end{proof}

\begin{cor} \label{cor:gr2}
  Let $I$ be a \gr{} ideal of $\kxn$. Then $I$ has a finite subset $G$
  that is a reduced Gr\"obner basis with respect to every admissible
  monomial ordering.
\end{cor}
\begin{proof}
  We choose an admissible ordering $\mo{a}$. Then $I$ has a reduced
  Gr\"obner basis $G$ with respect to $\mo{a}$; $G$ is then also
  minimal.
  By Theorem~\ref{thm:rigid-dominating}, every $g \in G$ has a
  dominating monomial.
  Hence 
  Corollary~\ref{cor:gr}\eqref{it:co2} implies that $G$ is a reduced
  Gr\"obner basis with respect to every admissible monomial ordering.
\end{proof}  
  
The converse of Corollary~\ref{cor:gr2} does not hold: take
$G = \{ x_1 + x_2 \}$ and $I := \langle G \rangle$. Then
$G$ is a reduced Gr\"obner basis with respect to every ordering,
but $\Init_{\mo{}} (I) = \langle x_1 \rangle$ if $x_2 \smo{} x_1$
and $\langle x_2 \rangle$ else.
Another example is provided by the seven element subset
$P = (\{-1,0\} \times \{0,1\}) \union (\{0,1\} \times \{-1,0\})$ of
$\Q^2$. Then $G = \{x^3-x,x^2 y+x y^2,y^3-y\}$ is a universal
Gr\"obner basis of $\I(P)$, but $\Init_{\mo{}} (\I(P)) =
\langle x^3, x^2 y, y^3 \rangle$ if $y \smo{} x$ and
$\Init_{\mo{}} (\I(P)) = \langle x^3, x y^2, y^3 \rangle$ if $x \smo{} y$.

\mycomment{
We will sometimes need the following criterion for testing whether
a set $G$ is a Gr\"obner basis. 
\begin{lem} \label{lem:delta}
  Let $\kk$ be a field, let $I$ be an ideal of $\kxn$,
  let $\mo{}$ be an admissible monomial ordering, 
  and let $G$ be a finite subset of $I$ such that
  $\cofil{\mo{}}{G}$ is finite and 
  $|\cofil{\mo{}}{G}| \le |\cofil{\mo{}}{I}|$.
  Then $G$ is a Gr\"obner basis of $I$ with respect to $\mo{}$.
\end{lem}  
\begin{proof}
  By definition, $G$ is a Gr\"obner basis of $I$ if and only
  if $\fil{\mo{}}{G} = \fil{\mo{}}{I}$.
    Since $G \subseteq I$, we have 
    $\fil{\mo{}}{G} \subseteq \fil{\mo{}}{I}$,
   and therefore 
   \begin{equation} \label{eq:cofil1}
     \cofil{\mo{}}{I} \subseteq \cofil{\mo{}}{G}.
   \end{equation}    
 This implies $|\cofil{\mo{}}{I}| \le |\cofil{\mo{}}{G}|$,
  and thus by assumption we have
  $|\cofil{\mo{}}{I}| = |\cofil{\mo{}}{G}|$. Now~\eqref{eq:cofil1}
  implies  $\cofil{\mo{}}{I} = \cofil{\mo{}}{G}$, and therefore
  $\fil{\mo{}}{I} = \fil{\mo{}}{G}$. Hence $G$ is a
  Gr\"obner basis of $I$ with respect to $\mo{}$.
\end{proof} }

For a given set $G$ of generators of an ideal, there is no obvious
way to check the Gr\"obner basis property $\cofil{\mo{}}{G} \subseteq
\cofil{\mo{}}{I}$ algorithmically. A fundamental result by
Buchberger \cite{Bu:EAZA, Bu:EAKF} tells
that $G \subseteq \kxn \setminus \{0\}$ is a Gr\"obner basis
of the ideal $\langle G \rangle$ that is generated by $G$
if and only if for all $f, g \in G$,
their $S$-polynomial
 $S(f,g) = \frac{\lcm (\LM (f), \LM(g))}{\LT (f)} f -
  \frac{\lcm (\LM (f), \LM(g))}{\LT (g)} g$ is either $0$ or
can be represented as a sum $\sum_{i = 1}^s
h_i g_i$ with $h_i \in \kvx$, $g_i \in G$ and $\LM (h_i g_i) \mo {}
\LM (S (f,g))$ for all $i \in \ul{s}$ with $h_i g_i \neq 0$. The condition was later weakened (cf., e.g., \cite{Bu:ACPA}) to
$\LM (h_i g_i) \smo{} \lcm (\LM (f), \LM(g))$.
In this case, we say that $\frac{\lcm (\LM (f), \LM(g))}{\LT (f)} f$ and
$\frac{\lcm (\LM (f), \LM(g))}{\LT (g)} g$ are \emph{connected by $G$
strictly below $\lcm (\LM (f), \LM (g))$}.
In the terminology of \cite[Section~5.4]{BW:GB},
this means that $S(f,g)$ has an $\mono{\gamma}$-representation by $G$ for some
$\mono{\gamma} \smo{} \lcm (\LM (f), \LM (g))$.
\begin{de}[cf. \cite{BW:GB} and \cite{Bu:ACPA}]
  Let $p, q \in \kxn$, let $\mu \in \NON$, let $F \subseteq \kxn$, and
  let $\mo{}$ be an admissible monomial ordering.
  We say that $p$ can be \emph{connected} to $q$ by $F$ strictly below
  $\mono{\mu}$ with respect to $\mo{}$ if there are $s \in \N_0$,
  $h_1, \ldots, h_s \in \kxn$, $f_1, \ldots, f_s \in F$ such that
  \[
  p - q = \sum_{i=1}^s h_i f_i
  \]
  and $\LM_{\mo{}} (h_i f_i) \smo{} \mono{\mu}$ for all $i \in \ul{s}$
  with $h_i f_i \neq 0$.
  In this case, we write $p \conn{\mono{\mu}}{F} q$.
\end{de}
In the following lemma, we list the salient properties of
this relation. Since in both the lemma and
its proof, we refer to only one monomial ordering, we simply write
$\LM (f)$ for $\LM_{\mo{}} (f)$.
\begin{lem} \label{lem:conn}
  Let $p,q,r \in \kxn$, let $F, G \subseteq \kxn$, let
  $\mu \in \NON$, and let $\mo{}$ be an admissible monomial ordering.
  Then we have:
  \begin{enumerate}
  \item \label{it:cn1} The relation $\conn{\mono{\mu}}{F}$ is
    an equivalence relation.  
  \item \label{it:cn2} If $F \subseteq G$ and $p \conn{\mono{\mu}}{F} q$,
         then $p \conn{\mono{\mu}}{G} q$.
  \item \label{it:cn3} If $p \mid q$, $q \neq 0$ and $r$ is monic,
        then $r \,q \conn{\LM(r q)}{\{p\}}  \LM(r) \, q$.       
  \end{enumerate} 
\end{lem}  
\begin{proof}
  \eqref{it:cn1} Reflexivity and symmetry follow directly from the definition.
  For transitivity, we observe that
  if $p-q = \sum_{i=1}^s h_i f_i$ and $q-r = \sum_{i=1}^t h'_i f'_i$, then 
  $p-r = \sum_{i=1}^s h_i f_i + \sum_{i=1}^t h'_i f'_i$.
  
  \eqref{it:cn2} is a direct consequence of the definition.

  \eqref{it:cn3}
  The claim is obviously true if $r = \LM(r)$. 
  If $r \neq \LM(r)$, then
  \begin{equation} \label{eq:repd}
    r \,q - \LM(r) \, q = (r - \LM(r)) \, q = \big((r - \LM(r)) \,  \frac{q}{p} \big) \, p.
  \end{equation}  
  Since $r$ is monic and $q \neq 0$, we have
  $\LM (r - \LM(r)) \smo{} \LM(r)$, and thus
  $\LM ((r - \LM(r)) \, q) = \LM (r - \LM(r)) \, \LM(q)
  \smo{} \LM (r) \, \LM(q) = \LM(rq)$. Therefore the representation
  in~\eqref{eq:repd} witnesses that  $r \,q \conn{\LM(r q)}{\{p\}}  \LM(r) \, q$.       
\end{proof}
  
For $f,g \in \kxn \setminus \{0\}$, we define $\mu(f,g)$ by
the equation $\mono{\mu (f,g)} = \lcm (\LM (f), \LM (g))$.
The fundamental $S$-polynomial theorem on Gr\"obner bases can now
be stated as follows:
\begin{thm}[{cf. \cite[Theorem~5.64]{BW:GB}}] \label{thm:spol}
  Let $G$ be a finite subset of $\kxn \setminus \{0\}$, let $\mo{}$ be an
  admissible monomial ordering. We assume that all
  $g \in G$ are monic, i.e., $\LC(g) = 1$ for all $g \in G$.
  Then $G$ is a Gr\"obner basis for $\langle G\rangle$ with respect
  to $\mo{}$ if and only if for 
  all $f, g \in G$, we have
  \begin{equation} \label{eq:spol}
  \frac{\mono{\mu(f,g)}}{\LM  (f)} f  \conn{\mono{\mu(f,g)}}{G}
  \frac{\mono{\mu(f,g)}}{\LM  (g)} g.
  \end{equation}  
\end{thm}
An important observation (Buchberger's First Criterion, {\cite{Bu:EAKF}, \cite[Lemma~5.66]{BW:GB}}) is that~\eqref{eq:spol} is always fulfilled
when $f$ and $g$ have coprime leading monomials, i.e., when $\LM(f)$
and $\LM(g)$ have no variables in common. To see this, 
we note that by Lemma~\ref{lem:conn}\eqref{it:cn3}, we have
\begin{equation} \label{eq:sp2}
  \LM (g) f \conn{\LM  (fg)}{\{f\}} g f
  \conn{\LM  (fg)}{\{g\}} \LM (f) g.
\end{equation}  
Since $\mono{\mu(f,g)} = \lcm (\LM(f), \LM(g)) = \LM  (f) \cdot \LM (g)$
because $\LM (f)$ and $\LM (g)$ are
coprime, we obtain
$\LM(g) = \frac{\mono{\mu(f,g)}}{\LM(f)}$
and
$\LM (f) = \frac{\mono{\mu(f,g)}}{\LM(g)}$.
Now observing that $\LM(fg) = \LM(f) \LM (g) = \mono{\mu(f,g)}$ and
$\{f,g\} \subseteq G$,~\eqref{eq:sp2} implies~\eqref{eq:spol}.
Hence such pairs $(f,g)$ with coprime leading monomials
do not have to be checked.

\section{Cartesian staircases}
From \cite{Al:CN}, we know that grids, i.e., finite
subsets of $\kn$ 
of the form $\bigtimes_{i \in \ul{n}} A_i$ are \gr.
In this section, we will see that grids belong to a much larger
class of sets that are all \gr: the class of Cartesian staircases.

For a set $T \subseteq \bigtimes_{i=1}^n T_i$ and $i \in \ul{n}$, we let
$\proj{i}{} : T \to T_i$ be the $i$th projection defined by
$\proj{i}{} (t_1, \ldots, t_n) = t_i$ for all $(t_1, \ldots, t_n) \in T$.
For $a, b \in \N_0 \cup \{\infty\}$, we let
$[a, b) := \{x \in \N_0 \mid a \le x < b\}$ and
  $[a, b] := \{x \in \N_0 \cup \{\infty\} \mid a \le x \le b \}$.
We call a subset
$B$ of $\NON$ a \emph{box} if there are
$a_1, \ldots, a_n \in \N_0 \cup \{\infty\}$ such that
$B = \bigtimes_{i=1}^n [0, a_i)$. A subset $D$ of $\NON$ is
  a \emph{staircase} if for all $\vb{a} \in D$ and
  for all $\vb{b} \in \NON$ with $\vb{b} \div \vb{a}$,
  we have $\vb{b} \in D$. Staircases have also been called
  \emph{order ideals}, \emph{downsets}, \emph{downward closed sets},
  or \emph{lower grids} (cf. \cite{De:ANOT}).
  The complement $\NON \setminus D$ of a staircase $D$ is upward closed and has,
  by Dickson's Lemma \cite[Lemma~A]{Di:FOTO}, finitely many
  minimal elements with respect to $\div$. These minimal elements
  are called the \emph{outer corners} of~$D$.

Let $n \in \N$, and let $T$ be a subset of $\NON$.
A mapping $\epsi: T \to \kn$ is called a \emph{Cartesian embedding}
if there exist $\epsi_1, \ldots, \epsi_n$ such that for each
$i \in \ul{n}$,
$\epsi_i$ is an injective function from $\proj{i}{} (T)$ to $\kk$
and 
\[ \epsi (t_1, \ldots, t_n) = (\epsi_1 (t_1), \ldots, \epsi_n(t_n)) \]
for all $(t_1, \ldots, t_n) \in T$. The mapping $\epsi_i$ is then
called the \emph{$i$th component} of $\epsi$.
The image of a box under a Cartesian embedding is called a \emph{grid},
the image of a staircase is called a \emph{Cartesian staircase}.
We will now prove that Cartesian staircases
are \gr. In fact, for a Cartesian staircase $S$, the ideal
$\Init_{\mo{}} (\I(S))$ can easily be determined.
\begin{thm} \label{thm:scgr}
  Let $n \in \N$, let $\kk$ be a field and let
  $S \subseteq \kn$ be a Cartesian staircase. Let $D
  \subseteq \NON$ be a staircase and
  let
  $\epsi$ be a Cartesian embedding
  from $D$ into $\kn$ with $\epsi (D) = S$.
  Let $C$ be the set of
  outer corners of $D$ and let $\mo{}$ be an admissible monomial ordering.
  Then $\I(S)$ has a reduced Gr\"obner basis $G$ with respect to
  $\mo{}$ such that the following conditions hold:
  \begin{enumerate}
      \item \label{it:sc1}
        \( \{\LM_{\mo{}} (g) \mid g \in G \}
          = \{\mono{\beta} \mid \beta \in C \} \), 
         \( \Init_{\mo{}} (\I(S)) = \langle \mono{\beta} \mid \beta \in C
          \rangle \)  and \( \cofil{\mo{}}{\I(S)} = \{\mono{\delta}
          \mid \delta \in D \}.
        \)
      \item \label{it:sc3} Each $g \in G$ has a dominating monomial.
  \end{enumerate}
  Furthermore, $S$ is \gr.
\end{thm}  
\begin{proof}
  For $j \in \proj{i}{D} (D)$, let $a_{i,j} := \epsi_i (j)$.
  Then
  \[
    S = \{ (a_{1,j_1}, \ldots, a_{n, j_n}) \mid (j_1, \ldots, j_n) \in D \}.
  \]  
  For each
  $\beta = (\beta_1, \ldots, \beta_n) \in C$, let
  \[
  p_{\beta} := \prod_{i = 1}^n \prod_{j = 0}^{\beta_i - 1} (x_i - a_{i,j}),
  \]
  and let
  \[
  G := \{ p_{\beta} \mid \beta \in C \}.
  \]
  We will now show that $G$ is a Gr\"obner basis for $\I (S)$
  with respect to $\mo{}$. To this end, 
   we first show that $G \subseteq \I(S)$. Let $s \in S$ and let
  $\beta \in C$.
  Then there is $\vb{j} = (j_1, \ldots, j_n) \in D$ such that
  $s = (a_{1, j_1}, \ldots, a_{n, j_n})$. Since $\vb{j} \in D$,
  we have $\beta \not\div \vb{j}$. Therefore, there is
  $i \in \ul{n}$ with $\beta_i > j_i$ and therefore
  the factor $x_i - a_{i, j_i}$ appears in $p_{\beta}$, making
  $p_{\beta}$ vanish at $s$. Thus $G \subseteq \I(S)$.

  Next, we prove
  \begin{equation} \label{eq:gbc}
  \fil{\mo{}}{G} = \fil{\mo{}}{ \{\mono{\beta} \mid \beta \in C\} }.
  \end{equation}
  To this end, we observe that for every $\beta \in C$,
  we have $\LM  (p_{\beta}) = \mono{\beta}$,
  and therefore
  \[
  \fil{\mo{}}{G} = \{ \mono{\alpha} \mid \alpha \in \NON \text{ and }
                         \exists \beta \in C :
                       \mono{\beta} \div \mono{\alpha} \}
                       =  \fil{\mo{}}{ \{\mono{\beta} \mid \beta \in C\} },
  \]
  which proves~\eqref{eq:gbc}.                      
  We complete the proof that $G$ is a Gr\"obner basis by showing
  \begin{equation} \label{eq:sg}
     \fil{\mo{}}{\I(S)} \subseteq \fil{\mo{}}{G}.
  \end{equation}
  Let $\mono{\alpha} \in \fil{\mo{}}{\I(S)}$.
  Then there is an $f \in \I(S) \setminus \{0\}$ such that
  $\LM  (f) \mid \mono{\alpha}$. Let
  $\mono{\gamma} := \LM  (f)$.
  We show that there is $\beta \in C$ with $\mono{\beta} \mid \mono{\gamma}$.
  Suppose that there is no such $\beta \in C$. Then
  $\gamma \in D$. Now let
  \[
      X := \{ (a_{1, j_1}, \ldots, a_{n, j_n}) \mid
        (j_1, \ldots, j_n) \div \gamma \}.
   \]
   Then $X \subseteq S$ and therefore $f \in \I (X)$.
   We know that $X$ is a grid and therefore
   by \cite[Theorem~1.1]{Al:CN}, $\Init_{\mo{}} (\I (X)) =
   \langle x_i^{\gamma_i + 1} \mid i \in \ul{n} \rangle$.
   Therefore, there is $i \in \ul{n}$ such that
   $x_i^{\gamma_i + 1} \mid \LM  (f) = \mono{\gamma}$,
   which is not possible. Thus there is $\beta \in C$ with
   $\mono{\beta} \mid \mono{\gamma}$ and therefore
   $\mono{\beta} \mid \mono{\alpha}$.
   Hence $\mono{\alpha} \in \fil{\mo{}}{ \{\mono{\beta} \mid \beta \in C\}}$,
   which by~\eqref{eq:gbc} is equal to 
   $\fil{\mo{}}{G}$. Thus, \eqref{eq:sg} holds, which implies that
   $G$ is a Gr\"obner basis of $\I(S)$ with respect to
   $\mo{}$. From the construction of $G$, we see that
   $\{\LM_{\mo{}} (g) \mid g \in G \}
   = \{\mono{\beta} \mid \beta \in C \}$.
   Since $G$ is a Gr\"obner basis, we have $\langle \LM_{\mo{}} (g) \mid g \in G \rangle =
   \Init_{\mo{}} (\I(S))$ and 
   \begin{multline*} \cofil{\mo{}}{\I(S)} = \cofil{\mo{}}{G}  =
   \{ \mono{\alpha} \mid \alpha \in \NON
    \text{ and there is no } \beta \in C \text{ with } \mono{\beta} \mid
   \mono{\alpha} \}  \\ =
   \{ \mono{\alpha} \mid \alpha \notin \NON \setminus D \} =
   \{ \mono{\delta} \mid \delta \in D \},
   \end{multline*}
   completing the proof of~\eqref{it:sc1}.
   We observe that each $p_{\beta} \in G$
    is a $(0,\ldots,0)$-lacunary polynomial by
   \cite[Lemma~3.2(1)]{ASZ:SAPN}. Thus each $p_{\beta}$ has
   a dominating monomial, completing the proof of~\eqref{it:sc3}.
   Now \eqref{it:rd3}$\Rightarrow$\eqref{it:rd1}
   of Theorem~\ref{thm:rigid-dominating} yields that $\I(S)$ is
   \gr.
   
   It remains to show that $G$ is reduced. Since $C$ is an antichain with respect to $\div$,
   $G$ is a
   minimal Gr\"obner basis of $\I(S)$. Now Corollary~\ref{cor:gr} yields
   that $G$ is a reduced Gr\"obner basis with respect to $\mo{}$.
    \end{proof}
As a corollary, we obtain a short proof for the fact that for
a Cartesian staircase $S \subseteq \kn$, its corresponding
staircase $D \subseteq \NON$ is uniquely determined:
\begin{cor}
  Let $S$ be a Cartesian staircase, let $D, D' \subseteq \NON$
  be staircases, and let $\epsi: D \to S$ and $\epsi' : D' \to S$
  be Cartesian embeddings from $D$ and $D'$ onto $S$.
  Then $D = D'$.
\end{cor}
\begin{proof}
  Let $\mo{}$ be an admissible monomial ordering.
  From Theorem~\ref{thm:scgr},
  we obtain
  $\{ \mono{\delta} \mid \delta \in D \} =
     \cofil{\mo{}}{\I(S)} =
     \{ \mono{\delta'} \mid \delta' \in D' \}$,
   and therefore $D = D'$.
\end{proof}  

\section{Closure properties of \gr{} sets} 
   The intersection of \gr{} sets need not be \gr:
   an example is given by $X = \{00, 10, 11\}$ and
   $Y = \{00, 01, 11\} \subseteq \Q^2$
   that are both Cartesian staircases and hence \gr.
   However, $X \cap Y = \{00,11\}$ is neither a Cartesian staircase
   nor \gr; we have $\I(X \cap Y) = \langle x^2-x, x - y, y^2- y \rangle$
   and thus $\Init_{\lex(x \smo{} y)} (\I(X \cap Y)) = \langle x^2, y \rangle$ and
   $\Init_{\lex(y \smo{} x)} (\I(X \cap Y)) = \langle  x, y^2\rangle$.
   The union of \gr{} sets need not be \gr, either:
   the singletons  $U = \{00\}$ and $V = \{ 11\}$ are both
   \gr, but their union is not. However, \gr ity is closed
   under coordinate projections. 
   For $T \subseteq \ul{n}$, let $\pi_T : \kn \to \kk^T$,
$\pi_T (x_1, \ldots, x_n) := (x_i)_{i \in T}$. Then we have:
   \begin{lem} \label{lem:projgr}
  Let $\kk$ be a field,
  let $P$ be a subset of $\kn$, and let $T$ be a nonempty subset
  of $\ul{n}$.
  \begin{enumerate}
  \item \label{it:p1} If $P$ is \gr, then $\pi_T (P)$ is \gr.
  \item \label{it:p2} If $P$ is a Cartesian staircase, then $\pi_T (P)$ is
    a Cartesian staircase.
  \end{enumerate}  
\end{lem}  
\begin{proof}
  \eqref{it:p1}
  Let $\mo{\lex}$ be a lexicographic ordering that
  satisfies $x_i \smo{} x_j$ for $i \in T$ and $j \not\in T$, and
  let
  $G$ be the reduced Gr\"obner basis of $\I(P)$ with
  respect to $\mo{\lex}$. We have
  $\I (\pi_T (P)) = \I(P) \cap \kk [x_i \mid i \in T]$.
  Now the elimination property of lexicographic Gr\"obner bases
  \cite[Proposition~6.15]{BW:GB}
  yields that $G \cap \kk [x_i \mid i \in T]$ is a
  Gr\"obner basis of
  $\I(P) \cap \kk [x_i \mid i \in T]  = \I (\pi_T (P))$.
  By Theorem~\ref{thm:rigid-dominating}, every polynomial in
  $G$ has a dominating monomial, and therefore
  a fortiori also every polynomial in $G \cap \kk [x_i \mid i \in T]$.
  But now the implication~\eqref{it:rd3}$\Rightarrow$\eqref{it:rd1}
  of this theorem tells that $\pi_T (P)$ is \gr.

  \eqref{it:p2}
  Now we assume that $P$ is a Cartesian staircase.
  Let $D \subseteq \NON$ be a staircase and $\epsi = (\epsi_i)_{i \in \ul{n}}$
  be a Cartesian embedding of $D$ into $P$ whose image is $P$.
  We observe that $\pi_T (D)$ is a staircase:
  Let $(a_i)_{i \in T} \in \pi_T (D)$, and let
  $(b_i)_{i \in T}$ be such that $b_i \le a_i$ for all $i \in T$.
  Let $(a_1, \ldots, a_n) \in D$ be such that
  $\pi_T (a_1, \ldots, a_n) = (a_i)_{i \in T}$.
  Then the tuple $(c_1, \ldots, c_n)$ defined by
  $c_i := b_i$ for $i \in T$ and $c_i := a_i$ for
  $i \in \ul{n} \setminus T$ satisfies
  $(c_1, \ldots, c_n) \div (a_1, \ldots, a_n)$
  and since $D$ is a staircase, we obtain
  $(c_1, \ldots, c_n) \in D$. Hence
  $(b_i)_{i \in T} = \pi_T (c_1, \ldots, c_n) \in \pi_T (D)$.
  This concludes the proof that $\pi_T (D)$ is a staircase.
  Now the tuple $(\epsi_i)_{i \in T}$ is a Cartesian
  embedding from $\pi_T (D)$ to $\pi_T (P)$ which proves that
  $\pi_T (P)$ is a Cartesian staircase.
\end{proof}  
Also the product of two \gr{} sets is \gr{}.
\begin{lem} \label{lem:prod}
  Let $\kk$ be a field, let $m,n \in \N$, and
  let $P \subseteq \kk^m$ and $Q \subseteq \kn$ be \gr.
  Then the set $X := P \times Q \subseteq \kk^{m + n}$ is
  \gr.
\end{lem}
\begin{proof}
  Let $\mo{}$ be the lexicographic monomial ordering
  with
  $y_n \smo{} \cdots \smo{} y_1 \smo{} x_m \smo{} \cdots \smo{} x_1$,
  let $F \subseteq \kk[x_1, \ldots, x_m]$ be a reduced Gr\"obner basis of
  $\I(P)$ with respect to $\lex(x_m \smo{} \cdots \smo{} x_1)$,
  and let
  $G \subseteq \kk[y_1, \ldots, y_n]$ be a reduced Gr\"obner basis of
  $\I(Q)$ with respect to $\lex(y_n \smo{} \cdots \smo{} y_1)$.
  Then clearly $F \cup G \subseteq \I(P \times Q)$. 
  We will show that $F \cup G$ is a Gr\"obner basis of $\I(P \times Q)$
  with respect to $\mo{}$
  by proving that every $h \in \I(P \times Q) \setminus \{0\}$ has a standard expression
  by $F \cup G$ with remainder $0$: then $\langle F \cup G \rangle =
  \I(P \times Q)$ and by \cite[Theorem~5.62]{BW:GB}, $F \cup G$
  is a Gr\"obner basis.
  Thus let $h \in \I (P \times Q) \setminus \{ 0 \}$, and let
  \[
  h = \sum_{i=1}^s a_i(\vb{x}, \vb{y}) f_i (\vb{x}) +
      \sum_{i=1}^t b_i(\vb{x}, \vb{y}) g_i (\vb{y}) + r(\vb{x}, \vb{y})
  \]
  be a standard expression of $h$ by $F \cup G$. We write
  \[
  r(\vb{x}, \vb{y}) = \sum_{\alpha \in \NOM} r_{\alpha} (\vb{y})
                                         \mono{\alpha}.    
 \]
 Let $\vb{b} \in Q$. Then the polynomial
 $r_{\vb{b}} (\vb{x}) := r(\vb{x}, \vb{b})$ satisfies
 $r_{\vb{b}} (\vb{x}) =  \sum_{\alpha \in \NOM} r_{\alpha} (\vb{b}) \mono{\alpha} \in \I(P)$.
 Suppose $r_{\vb{b}} \neq 0$. Then there is $f \in F$
 such that $\LM(f) \mid \LM (r_{\vb{b}})$. For every monomial
 $\mono{\alpha} \in \Mon (r_{\vb{b}})$, there is $\beta \in \NON$
 such that 
 $\mono{\alpha} \monoy{\beta} \in \Mon (r)$. Hence $\LM(f)$ divides
 a monomial in $r$, contradicting the fact that $r$ is the remainder
 in a standard expression.
 Thus $r_{\vb{b}} = 0$, which means that
 for all $\alpha \in \NOM$, we have $r_{\alpha} (\vb{b}) = 0$.
 Hence for all $\alpha \in \NOM$, we have
 $r_{\alpha} (\vb{y}) \in \I(Q)$. Now suppose that
 $\alpha \in \NOM$ is such that $r_{\alpha} \neq 0$. Then
 since $r_{\alpha} \in \I(Q)$,
 there is $g \in G$ such that $\LM(g) \mid \LM (r_{\alpha})$.
 Hence $\LM (g) \mid \LM (r_{\alpha}) \mono{\alpha} \in \Mon (r)$,
 which contradicts the fact that $r$ is a remainder in a standard
 expression.  Thus for all $\alpha \in \NOM$, we have
 $r_{\alpha} = 0$, which implies that $r = 0$.
 Hence $h$ has a standard expression by $F \cup G$ with remainder~$0$,
 which completes the proof that $F \cup G$ is a Gr\"obner basis
 of $\I(P \times Q)$ with respect to $\mo{}$.

 By \eqref{it:rd1}$\Rightarrow$\eqref{it:rd2} of
 Theorem~\ref{thm:rigid-dominating}, every element of $F \cup G$ has
 a dominating monomial, and now the implication
 \eqref{it:rd3}$\Rightarrow$\eqref{it:rd1} of the same theorem
 yields that $P \times Q$ is \gr.
 \end{proof}

\section{Points in the plane}
In this section, we will see that a finite subset of $\kt$
is \gr{} if and only if it is a Cartesian staircase.
As a preparation, we need some information on the
vanishing ideal of a finite subset $P$ of the plane $\kt$.
We first recall that the irreducible monomials modulo $\I(P)$ with respect to
the lexicographic order (i.e., the set
$\cofil{\mo{\lex}}{\I(P)}$) have a convenient combinatorial
description (cf. \cite{CM:FAST}).
Here, we report a self-contained version of the case $n=2$.
For the set $P \subseteq \kt$ and $\eta \in \kk$ we define
\[
   P^{\eta}  :=   \{ \xi \in \kk \mid (\xi, \eta) \in P \},
\]
and for $\xi \in \kk$, let
\[
P_{\xi}  :=   \{ \eta \in \kk \mid (\xi, \eta) \in P \}.
\]
Furthermore, we define the projection $\pi_2$ by
$\pi_2 (\xi, \eta) = \eta$.
\begin{lem} \label{lem:monomials}
  Let $\kk$ be a field, let $P$ be a finite subset of $\kt$, and let
  $\mo{\lex(y \smo{} x)}$ be the lexicographic monomial ordering on
  $\kk[x,y]$ with $y \smo{} x$.
  Then
  \begin{multline} \label{eq:DI}
    \cofil{\mo{\lex(y \smo{} x)}}{\I(P)} 
       = \Big\{ x^i y^j \mid i,j \in \N_0, 
     j < \# \big\{ \eta \in \kk \mid
     i < \# \{ \xi \in \kk \mid (\xi, \eta) \in P \} \big\} \Big\} \\
     =
     \Big\{ x^i y^j \mid i,j \in \N_0, 
     j < \# \big\{ \eta \in \kk \mid
     i < \# P^{\eta} \big\} \Big\}.
  \end{multline}
\end{lem}
\begin{proof}
  We first prove by induction on $i$ that for each finite subset
  $P$ of $\kt$ and with
  \[
    j :=
   \# \{ \eta \in \kk \mid
   i < \# P^{\eta}
   \} 
  \] 
  we have
  \begin{equation} \label{eq:ijinit}
    x^i y^j \in \Init_{\mo{\lex(y \smo{} x)}} (\I (P)).
  \end{equation}  
  For the induction basis, let $i = 0$, and let
  $\eta_1, \ldots, \eta_j \in \kk$ be the $j$ distinct
  elements in $\pi_2 (P)$. Then the polynomial
  $f (x,y) := \prod_{k=1}^j (y - \eta_k)$ vanishes on $P$,
  and $\LM_{\mo{\lex(y \smo{} x)}} (f) = y^j$.

  For the induction step, assume that $i \ge 1$.
  Let $m := \# \proj{2}{} (P)$ and
  $\{\eta_1, \ldots, \eta_m\} := \proj{2}{} (P)$.
  We choose $\xi_1, \ldots, \xi_m \in \kk$ such that
  $(\xi_i, \eta_i) \in P$ for all $i \in \ul{m}$.
  By interpolation, we obtain $f \in \kk [y]$ such that
  $\xi_i = f(\eta_i)$ for all $i \in \ul{m}$.
  Let $Q := P \setminus \{ (\xi_i, \eta_i) \mid i \in \ul{m} \}$.
  We observe that
  \begin{equation*}
     j =   \# \{ \eta \in \kk \mid
     i < \# P^{\eta} \} \\
      =   \# \{ \eta \in \kk \mid
      i - 1 < \# Q^{\eta} \}.
  \end{equation*}
  Hence, by the induction hypothesis, $x^{i-1} y^j \in \Init_{\mo{\lex(y \smo{} x)}} (\I(Q))$.
  Thus there is $g \in \I(Q)$
  with $\LM_{\mo{\lex(y \smo{} x)}} (g) = x^{i-1} y^j$.
  Now let $h(x,y) := (x - f(y))g(x,y)$. Then $h \in \I(P)$
  and $\LM_{\mo{\lex(y \smo{} x)}} (h) = x^i y^j$, completing the proof of~\eqref{eq:ijinit}.
  This proves the $\subseteq$-inclusion of \eqref{eq:DI} because
  by~\eqref{eq:ijinit}, for all $(i,j') \in \NOZ$ with
  \( j' \ge \# \{ \eta \in \kk \mid i < \# P^{\eta} \}, \) we have
  $x^i y^{j'} \in \fil{\mo{\lex(y \smo{} x)}}{\I(P)}$. In order to show equality,
  we show that both sides of~\eqref{eq:DI} contain the same number of elements.
   To this end,  we compute the number of elements in either side of~\eqref{eq:DI}.
  For the left hand side, we observe that
  $|\cofil{\mo{\lex(y \smo{} x)}}{\I(P)}| = |P|$ (for a proof, see, e.g.,
  \cite[p.22, Equation~(9.1)]{ASZ:SAPN}).
  For counting the elements in the right hand side of~\eqref{eq:DI},
  we first observe that for a finite family $(A_i)_{i \in I}$ 
  of finite sets, we have
  \begin{equation} \label{eq:sumai}
    \sum_{i \in I} \# A_i = \sum_{k \in \N_0} \# \{ i \in I \mid
   k < \# A_i \}
  \end{equation}
  because
  \begin{multline*}
    \sum_{i \in I} \# A_i =
    \sum_{k \in \N_0} k \cdot \# \{ i \in I \mid k = \# A_i \} \\ =
      \sum_{k \in \N_0} k \cdot \# \{i \in I \mid k-1 < \# A_i \}
        - \sum_{k \in \N_0} k \cdot \# \{i \in I \mid k < \# A_i \} \\
       = \sum_{k \in \N_0} (k + 1) \cdot \# \{i \in I \mid k < \# A_i \}
        - \sum_{k \in \N_0} k \cdot \# \{i \in I \mid k < \# A_i \} \\
          = \sum_{k \in \N_0} \# \{i \in I \mid k < \# A_i \}.
  \end{multline*}
  Now we apply~\eqref{eq:sumai}
  to $(P^{\eta})_{\eta \in \proj{2}{} (P)}$
    and obtain
    \begin{equation*}
      \#P = \sum_{\eta \in \proj{2}{} (P)} \# P^{\eta}
      = \sum_{k \in \N_0}
         \# \{ \eta \in \proj{2}{} (P) \mid
        k <  \# P^{\eta} \}.
    \end{equation*}
    Applying~\eqref{eq:sumai} to the family
    $(\{ \eta \in \proj{2}{} (P) \mid k < \# P^{\eta} \})_{k \in \N_0}$,
    we obtain
    \begin{equation*}
    \sum_{k \in \N_0}
         \# \{ \eta \in \proj{2}{} (P) \mid
        k < \# P^{\eta}\}
       =
    \sum_{l \in \N_0}
         \# \big\{k \in \N_0 \mid l < \# \{ \eta \in \proj{2}{} (P) \mid
        k < \# P^{\eta} \} \big\}.
    \end{equation*}
    Denoting the right hand side of~\eqref{eq:DI} by $R$, this can
    be written as
    \begin{equation*}
      \sum_{l \in \N_0} \# \{ k \in \N_0 \mid
      x^k y^l \in R \} \\
      =
      \# \{ (k,l) \in \NOZ \mid x^k y^l \in R  \}= \# R.
    \end{equation*}  
    Hence we have proved that the right hand side of~\eqref{eq:DI}
    has exactly $\# P$ elements.

    Since the left and the right hand side of~\eqref{eq:DI} have the same
    number of elements and we already know the $\subseteq$-inclusion,
    we conclude that~\eqref{eq:DI} holds.
\end{proof}

\begin{thm} \label{thm:k2}
  Let $S$ be a finite subset of $\kt$. Then $S$ is \gr{} if and only
  if $S$ is a Cartesian staircase.
\end{thm}
\begin{proof}
  The ``if''-direction follows from Theorem~\ref{thm:scgr}.

  For proving the ``only if''-direction, we assume that $S$
  is \gr. We proceed by induction on $\#S$ to show that $S$
  is a Cartesian staircase. For $\#S = 0$, we observe that
  the empty set is a staircase by definition.
  For the induction step, we assume that $\#S \ge 1$.
  For $\xi$ and $\eta$ in $\kk$, we let
  \[
  \begin{array}{rcl}
    S^{\eta} & := & \{ \xi \in \kk \mid (\xi, \eta) \in S \} \text{ and } \\
    S_{\xi} & := & \{ \eta \in \kk \mid (\xi, \eta) \in S\}.
  \end{array}
  \]
  Let $\eta_1 \in \kk$ be such that $\# S^{\eta_1}$ is minimal in
  $\{\# S^{\eta} \mid \eta \in \proj{2}{} (S) \}$, let
  $r := \# S^{\eta_1}$, and let $m := \# \proj{2}{} (S)$. Then 
  $\{ \eta \in \kk \mid r - 1 < \# S^{\eta} \} = \proj{2}{} (S)$,
  and thus $\# \{ \eta \in \kk \mid r - 1 < \# S^{\eta} \} = m$.
  Now Lemma~\ref{lem:monomials} yields $x^{r-1} y^{m-1} \in
  \cofil{\lex(y \smo{} x)}{\I(S)}$. Since $S$ is \gr, we therefore have
  $x^{r-1} y^{m-1} \in \cofil{\lex(x \smo{} y)}{\I(S)}$.
  Thus by Lemma~\ref{lem:monomials},
  we have
  \[
  r-1 < \# \{ \xi \in \kk \mid m - 1 < \# S_{\xi} \}.
  \]
  Since $S_{\xi} \subseteq \proj{2}{} (S)$  for all $\xi \in \kk$,
  $m - 1 < \# S_{\xi}$ is equivalent to $S_{\xi} = \proj{2}{} (S)$,
  and therefore
  \begin{equation*} \label{eq:lr}
  r-1 < \# \{ \xi \in \kk \mid S_{\xi} = \proj{2}{} (S) \} =
  \# \{ \xi \in \kk \mid \forall \eta \in \proj{2}{} (S) :
  (\xi, \eta) \in S \}.
  \end{equation*}
  Since
  \begin{equation} \label{eq:subset}
     \{ \xi \in \kk \mid \forall \eta \in \proj{2}{} (S) :
  (\xi, \eta) \in S \}
      \subseteq
      \{ \xi \in \kk \mid (\xi, \eta_1) \in S \},
  \end{equation}
  we have
  \begin{equation*} %
  \# \{ \xi \in \kk \mid S_{\xi} = \proj{2}{} (S) \}
  \le
  \# \{ \xi \in \kk \mid (\xi, \eta_1) \in S \} = \# S^{\eta_1} = r.
  \end{equation*}
  Thus we must have equality in~\eqref{eq:subset}, which means that
  $S^{\eta_1} \subseteq S^{\eta}$ for all $\eta \in \proj{2}{} (S)$.
  Therefore,
  \[
  S^{\eta_1} \times \proj{2}{} (S) \subseteq S.
  \]

  Now let $T := S \setminus (S^{\eta_1} \times \proj{2}{} (S))$.
  We will construct a Gr\"obner basis of $\I(T)$.
  As a preparation, we first show that  all $f \in \I(S)$ with
  $\deg_y (f) < m$ are divisible by 
  $\prod_{\xi \in S^{\eta_1}} (x - \xi)$.
  To this end, we use polynomial division to obtain $g,s$ with
  \[
  f(x,y) = g(x,y) \prod_{\xi \in S^{\eta_1}} (x - \xi)  + s(x,y)
  \]
  and $\deg_y (s) \le \deg_y (f) < m$ and $\deg_x (s) < r$.
  Now $s(x,y)$ vanishes on $S^{\eta_1} \times \proj{2}{} (S)$.
  The vanishing ideal of the grid $S^{\eta_1} \times \proj{2}{} (S)$
  satisfies
   \(\Init_{\lex(y \smo{} x)} (\I (S^{\eta_1} \times \proj{2}{} (S))) =
   \langle x^r, y^m \rangle. \) Now if $s \neq 0$, then
   $x^r \mid \LM_{\lex(y \smo{} x)} (s)$ or $y^m \mid \LM_{\lex(y \smo{} x)} (s)$.
   Either divisibility contradicts the degree bounds, and thus
   $s = 0$. This concludes the proof that  $\prod_{\xi \in S^{\eta_1}} (x - \xi) \mid f$.

   Furthermore, we have $\eta_1 \not\in \proj{2}{} (T)$.
   Suppose $\eta_1 \in \proj{2}{} (T)$. Then
   there is $\xi \in \kk$ such that $(\xi, \eta_1) \in T$.
   Hence
   $\xi \in S^{\eta_1}$ and thus
   $(\xi, \eta_1) \in S^{\eta_1} \times \pi_2 (S)$,
   and therefore $(\xi, \eta_1) \not\in T$ by the definition of $T$.
   This contradiction proves $\eta_1 \not\in \proj{2}{} (T)$.  Therefore
   $\proj{2}{} (T) \subset \proj{2}{} (S)$ and
   $\# \proj{2}{} (T) < m$.

      Let $G$ be a reduced Gr\"obner basis of $\I(S)$ with respect to
      the lexicographic order with $y \smo{} x$. Since
      $\I(S) \cap \kk[y] = \I (\proj{2}{} (S)) =
      \langle \prod_{\eta \in \proj{2}{}(S)} (y - \eta) \rangle$,
      the elimination property of lexicographic Gr\"obner
      bases yields $\prod_{\eta \in \proj{2}{}(S)} (y - \eta) \in G$.
      Since
   $G$ is reduced, all other
   polynomials $g \in G$ satisfy $\deg_y (g) < m$, and are therefore
   divisible by $\prod_{\xi \in S^{\eta_1}} (x - \xi)$.
     We claim that 
   \[
   H := \{ g \, / \prod_{\xi \in S^{\eta_1}} (x - \xi) \mid g \in G, \deg_y (g) < m\}
   \]
   is a Gr\"obner basis of $\I(T)$ with respect to
   the lexicographic order with $y \smo{} x$.
   First, we show that $H \subseteq \I (T)$.
   Let $g \in G$ with $\deg_y (g) < m$, and let
   $(\xi, \eta) \in T$. Then $\xi \notin S^{\eta_1}$
   and since $g (\xi, \eta) = 0$ and
   $\prod_{\xi' \in S^{\eta_1}} (x - \xi')$ is nonzero for $x := \xi$,
   $g \, / \prod_{\xi' \in S^{\eta_1}} (x - \xi')$ vanishes at $(\xi, \eta)$. 
   Hence $H \subseteq \I (T)$.
   Now we prove that the leading monomial of every polynomial
   $f \in \I(T) \setminus \{0\}$ is divisible by $\LM_{\lex(y \smo{} x)} (h)$
   for some $h \in H$; all leading monomials
   in the remainder of this proof are computed with respect to the
   lexicographic order with $y \smo{} x$.
   Let $f \in \I(T) \setminus \{0\}$. Then $p (x, y) := f(x,y) \prod_{\xi \in S^{\eta_1}} (x - \xi)$
   is an element of $\I(S)$. Thus there is $g \in G$ such that
   $$\LM (g) \mid \LM (f \prod_{\xi \in S^{\eta_1}} (x - \xi)) =
          x^r \LM (f).$$

          We first consider the case that $g = \prod_{\eta \in \proj{2}{}(S)} (y - \eta)$.
   Then $y^{|\pi_2 (S)|} \mid \LM (f)$.
    We  observe that
    $\prod_{\eta \in \proj{2}{} (T)} (y - \eta) \cdot \prod_{\xi \in S^{\eta_1}} (x - \xi)$
    is an element of $\I(S)$, and therefore
    there is a $g' \in G$ with $\LM (g') \mid x^r y^{|\proj{2}{} (T)|}$.
    Since $|\pi_2 (T)| \le |\pi_2 (S)|$, we have
    $\LM (g') \mid x^r \LM (f)$.
    From $|\proj{2}{} (T)| < |\proj{2}{} (S)|$, we obtain $\deg_y (g') < m$ and
    $g' \neq g$. Hence $g'$ is divisible by $\prod_{\xi \in S^{\eta_1}} (x - \xi)$,
    and so from
    $\LM (g')  \mid x^r \LM (f)$ we obtain
   $\LM (g' \, /\prod_{\xi \in S^{\eta_1}} (x - \xi)) \mid \LM (f)$, and therefore
    $\LM (f) \in \langle  \LM (h) \mid h \in H  \rangle$.

    We now consider the case that $g \neq \prod_{\eta \in \proj{2}{}(S)} (y - \eta)$.
    In this case, $\LM (g) = x^r \LM (g \, / \prod_{\xi \in S^{\eta_1}} (x - \xi))$,
   and thus $\LM (g \, / \prod_{\xi \in S^{\eta_1}} (x - \xi)) \mid \LM (f)$,
   yielding the same conclusion that  $\LM (f) \in \langle  \LM (h) \mid h \in H  \rangle$.
                   
   Hence $H$ is a Gr\"obner basis of $\I (T)$. Each $h \in H$
   is obtained by dividing a
   $(0,\ldots,0)$-lacunary polynomial by a $(0,\ldots,0)$-lacunary
   polynomial. From \cite[Lemma~3.2(2)]{ASZ:SAPN}, we know that such quotients
   are again $(0,\ldots,0)$-lacunary. Thus each
   $h \in H$ has a dominating monomial and so by
   Theorem~\ref{thm:rigid-dominating}, $T$ is \gr.
   Therefore, by the induction hypothesis the set
   $T$ is a Cartesian staircase.
   Let $a_1 := \# \proj{1}{} (T)$,
   $a_2 := \# \proj{2}{} (T)$, let
   $(\epsi_1, \epsi_2)$ be the Cartesian embedding from the staircase
   $B \subseteq [0,a_1) \times [0, a_2)$ to $T$, let
       $S^{\eta_1} = \{\xi_1, \ldots, \xi_r \}$,
       and let $\proj{2}{} (S) \setminus \proj{2}{} ( T) =
       \{\mu_1, \ldots, \mu_s\}$.
       We define
       $\epsi_1' (i) := \xi_{i+1}$ for $i < r$ and
       $\epsi_1' (r + i) := \epsi_1 (i)$ for $i \in [0, a_1)$,
         and let $\epsi_2' (j) := \epsi_2 (j)$ for $j \in [0, a_2)$ and
    $\epsi_2' (j) := \mu_{j-a_2 + 1}$ for
   $j \in [a_2, a_2 + s)$. Then
    $(\epsi_1', \epsi_2')$ is a Cartesian embedding from
   the staircase $B' \subseteq [0, r + a_1) \times [0, a_2 + s)$
       with $B' := [0, r)  \times [0, a_2 + s) \cup
       \{ (i,j) \in \NOZ \mid (i-r, j) \in B \}$ to $S$.
       Thus $S$ is a Cartesian staircase.
       \end{proof} 

\section{Unions of two grids in higher dimensions}
In this section, we obtain a complete characterization of when
the union of two finite grids in $\kn$ is \gr. For $F \subseteq
\kxn$, we let \( \V(F) := \{ \vb{a} \in \kn \mid
f (\vb{a}) = 0  \text{ for all } f \in F \} \)
be the set of common zeros of $F$.
For a finite subset $T$ of $\kk$, we define
$c_T (x) := \prod_{t \in T} (x - t)$.
\begin{lem} \label{lem:i4}
  Let $A = \bigtimes_{i=1}^n A_i$ and $B = \bigtimes_{i=1}^n B_i$
  be nonempty finite grids over the field $\ob{K}$, let
  \[
  \begin{array}{rcl}
    I_1 & := & \{ i \in \ul{n} \mid A_i = B_i \}, \\
    I_2 & := & \{ i \in \ul{n} \mid A_i \subset B_i \}, \\
    I_3 & := & \{ i \in \ul{n} \mid A_i \supset B_i \}, \\
    I_4 & := & \{ i \in \ul{n} \mid A_i \not\subseteq B_i \text{ and }
    B_i \not \subseteq A_i \},
  \end{array}
  \]
  let
  \[
  G := \{ c_{A_i \cup B_i} (x_i) \mid i \in \ul{n} \}
        \cup
        \{ c_{A_i} (x_i) \cdot  c_{B_j} (x_j) \mid 
    i \in I_2 \union I_4,
    j \in I_3 \union I_4, i \neq j \},
    \]
  and let $\mo{}$ be an admissible monomial ordering.
  Then
  \begin{equation} \label{eq:idgen}
    \I (A \cup B) = \langle G \rangle.
  \end{equation}  
  Furthermore, if $|I_4| \le 1$, then $G$ is a Gr\"obner basis
  for $\I(A \cup B)$ with respect to $\mo{}$.
\end{lem}
\begin{proof}
  For $i \in \ul{n}$, we abbreviate
  \begin{equation} \label{eq:abbr}
    a_i := c_{A_i} (x_i), b_i := c_{B_i}(x_i), u_i := c_{A_i \cup B_i} (x_i).
  \end{equation}  
  We observe that
  \begin{equation*}
      A \cup B = \V ( \{ a_i \mid i \in \ul{n} \} )
       \cup \V ( \{ b_j \mid j \in \ul{n} \} ) 
       = \V ( \{ a_i b_j \mid i,j \in \ul{n} \} ).
  \end{equation*}     
  Let $X := \bigtimes_{i=1}^n (A_i \cup B_i)$.
  Then $\I(X) = \langle u_i \mid i \in \ul{n} \rangle$.
  Setting $J := \{ a_i b_j \mid i,j \in \ul{n} \}$, we have
  $\V(J) = A \cup B$ and $A \cup B \subseteq X$,
  and thus $X \cap \V(J) = A \cup B$.
  By Clark's Finitesatz \cite[Theorem~7]{Cl:TCNR},
  we have $\I (X \cap \V(J)) = \I(X) + \langle J \rangle$, and therefore
  \[
  \I (A \cup B) = 
     \langle u_i \mid i \in \ul{n} 
                  \rangle +
           \langle a_ib_j \mid 
                   i,j \in \ul{n} \rangle.
                   \]
  Now we observe that if $i \in I_1 \cup I_3$, then
  $B_i \subseteq A_i$ and therefore
  $a_i = u_i$. Thus for every $j \in \ul{n}$, we have
  $a_i b_j \in \langle u_i \rangle$.
  If $j \in I_1 \cup I_2$, we have $A_j \subseteq B_j$ and thus
  $b_j = u_j$ and therefore 
  $a_i b_j \in \langle u_j \rangle$.
  If $i = j$, then $a_i b_j = a_i b_i$ is a multiple of $u_i$.
  Hence the generators $a_i b_j$ with $i \in I_1 \cup I_3$ or $j \in I_1 \cup I_2$
  or $i = j$ 
  can be omitted. Omitting those, only the generators $a_i b_j$
  with $i \in I_2 \cup I_4$, $j \in I_3 \cup I_4$ and $i \neq j$
  remain, resulting in
  the generators given in~\eqref{eq:idgen}.

  Now we assume $|I_4| \le 1$ and show that
  \[
  G = \{u_i \mid i \in \ul{n}\} \cup \{a_i b_j \mid
  i \in I_2 \cup I_4, j \in I_3 \cup I_4, i \neq j \} \]
  is a Gr\"obner basis with respect to $\mo{}$ by using
  Theorem~\ref{thm:spol}.
  For $i \in \ul{n}$, we define $\alpha_i$, $\beta_i$ and $\nu_i$
  by
  \[
      x_i^{\alpha_i} = \LM (a_i),\, x_i^{\beta_i} = \LM (b_i),\,
      x_i^{\nu_i} = \LM (u_i).
  \]
  Hence $\alpha_i = |A_i|$, $\beta_i = |B_i|$ and $\nu_i = |A_i \cup B_i|$.

  Let $f, g \in G$ with $f \neq g$.

  \textbf{Case} 1: \emph{$f = u_i$ and $g = u_j$}: In this case, $f$ and $g$ have coprime leading monomials, and hence
  $\frac{\mono{\mu(f,g)}}{\LM(f)} f
    \conn{\mono{\mu(f,g)}}{G}
    \frac{\mono{\mu(f,g)}}{\LM(g)} g$ by the argument
    given after Theorem~\ref{thm:spol}.

  \textbf{Case} 2: \emph{$f = u_i$ and $g = a_k b_l$ with $k \in I_2 \cup I_4$,
  $l \in I_3 \cup I_4$ and $k \neq l$}:

  \textbf{Case} 2.1: \emph{$i \neq k$ and $i \neq l$}:
  In this case, $f$ and $g$ have coprime leading monomials.

  \textbf{Case} 2.2: \emph{$i = k$}: In this case, $\mono{\mu(f,g)} = \lcm (\LM (u_i), \LM (a_i b_l))
    = x_i^{\nu_i} x_l^{\beta_l}$. Then
  \[
  \frac{\mono{\mu(f,g)}}{\LM(f)} f = x_l^{\beta_l} u_i \text{ and }
  \frac{\mono{\mu(f,g)}}{\LM(g)} g = x_i^{\nu_i - \alpha_i} a_i b_l.
  \]
  Now using Lemma~\ref{lem:conn}\eqref{it:cn3}, we obtain 
  \[
  x_l^{\beta_l} u_i
  =
  \LM (b_l) u_i
  \conn{x_i^{\nu_i} x_l^{\beta_l}}{\{u_i\}}
  b_l u_i
  =
  \frac{u_i}{a_i} a_i b_l
      \conn{x_i^{\nu_i} x_l^{\beta_l}}{\{a_i b_l\}}
      \LM (\frac{u_i}{a_i})  a_i b_l
  =
  x_i^{\nu_i - \alpha_i} a_i b_l,
  \]
  and therefore since both $u_i$ and $a_i b_l$ are elements of $G$, items
  \eqref{it:cn1} and~\eqref{it:cn2} of
  Lemma~\ref{lem:conn} yield
   $\frac{\mono{\mu(f,g)}}{\LM(f)} f
    \conn{\mono{\mu(f,g)}}{G}
    \frac{\mono{\mu(f,g)}}{\LM(g)} g$.

 \textbf{Case} 2.3: \emph{$i = l$}: In this case,
    $\mono{\mu(f,g)} = \lcm (\LM (u_i), \LM (a_k b_i))
    = x_i^{\nu_i} x_k^{\alpha_k}$. Then
  \[
  \frac{\mono{\mu(f,g)}}{\LM(f)} f = x_k^{\alpha_k} u_i \text{ and }
  \frac{\mono{\mu(f,g)}}{\LM(g)} g = x_i^{\nu_i - \beta_i} a_k b_i.
  \]
  Now using Lemma~\ref{lem:conn}, we obtain
  \[
  x_k^{\alpha_k} u_i
  =
  \LM (a_k) u_i
  \conn{x_i^{\nu_i} x_k^{\alpha_k}}{\{u_i\}}
   a_k u_i
  =
  \frac{u_i}{b_i} a_k b_i
      \conn{x_i^{\nu_i} x_k^{\alpha_k}}{\{a_k b_i\}}
      \LM (\frac{u_i}{b_i})  a_k b_i
  =
  x_i^{\nu_i - \beta_i} a_k b_i,
  \]
  and therefore since both $u_i$ and $a_k b_i$ are elements of $G$,
   $\frac{\mono{\mu(f,g)}}{\LM(f)} f
    \conn{\mono{\mu(f,g)}}{G}
    \frac{\mono{\mu(f,g)}}{\LM(g)} g$.

 \textbf{Case} 3: \emph{$f = a_i b_j$ and $g = a_k b_l$
    with $i, k \in I_2 \cup I_4$, $j,l \in I_3 \cup I_4$,
    $i \neq j$, $k \neq l$, and $(i,j) \neq (k,l)$}:
 We note that for symmetry reasons, we will not need to consider the case that
 $i \in I_4$ and $k \in I_2$ because the polynomials connected in this
 case will have already been connected in the case where $i \in I_2$ and $k \in I_4$.
 
 \textbf{Case} 3.1: \emph{$i \in I_2$ and $k \in I_2$}:
 In this case, we have $i \neq l$ because $l \not\in I_2$
 and $j \neq k$ because $j \not\in I_2$.
 
 \textbf{Case} 3.1.1: \emph{$i = k$}:
 In this case, $\# \{i,j,l\} = 3$.
 Hence
 $\mono{\mu(f,g)} = \lcm (\LM (a_i b_j), \LM (a_i b_l))
    = x_i^{\alpha_i} x_j^{\beta_j} x_l^{\beta_l}$ and 
  \[
  \frac{\mono{\mu(f,g)}}{\LM(f)} f = x_l^{\beta_l} a_i b_j \text{ and }
  \frac{\mono{\mu(f,g)}}{\LM(g)} g = x_j^{\beta_j} a_i b_l.
  \]
  Now using Lemma~\ref{lem:conn}, we obtain
 \[
      x_l^{\beta_l} a_i b_j 
      =
     \LM (b_l) a_i b_j 
     \conn{x_i^{\alpha_i} x_j^{\beta_j} x_l^{\beta_l}}{\{a_i b_j\}}
     b_l a_i b_j
     \conn{x_i^{\alpha_i} x_j^{\beta_j} x_l^{\beta_l}}{\{a_i b_l\}}
     b_l a_i \LM(b_j) 
     =
     x_j^{\beta_j} a_i b_l,
     \]
  and therefore since both $a_i b_j$ and $a_k b_l$ are elements of $G$,
   $\frac{\mono{\mu(f,g)}}{\LM(f)} f
    \conn{\mono{\mu(f,g)}}{G}
    \frac{\mono{\mu(f,g)}}{\LM(g)} g$.
    
\textbf{Case} 3.1.2: \emph{$i \neq k$ and $j = l$}:
In this case, $\# \{i,j,k \} = 3$.
 Hence
 $\mono{\mu(f,g)} = \lcm (\LM (a_i b_j), \LM (a_k b_j))
    = x_i^{\alpha_i} x_j^{\beta_j} x_k^{\alpha_k}$ and 
  \[
  \frac{\mono{\mu(f,g)}}{\LM(f)} f = x_k^{\alpha_k} a_i b_j \text{ and }
  \frac{\mono{\mu(f,g)}}{\LM(g)} g = x_i^{\alpha_i} a_k b_j.
  \]
  Now using Lemma~\ref{lem:conn}, we obtain
  \[
      x_k^{\alpha_k} a_i b_j 
      =
     \LM (a_k) a_i b_j 
     \conn{x_i^{\alpha_i} x_j^{\beta_j} x_k^{\alpha_k}}{\{a_i b_j\}}
     a_k a_i b_j
     \conn{x_i^{\alpha_i} x_j^{\beta_j} x_k^{\alpha_k}}{\{a_k b_j\}}
     \LM(a_i) a_k b_j
     =
     x_i^{\alpha_i} a_k b_j,
     \]
  and therefore since both $a_i b_j$ and $a_k b_j$ are elements of $G$,
   $\frac{\mono{\mu(f,g)}}{\LM(f)} f
    \conn{\mono{\mu(f,g)}}{G}
    \frac{\mono{\mu(f,g)}}{\LM(g)} g$.
  
\textbf{Case} 3.1.3: \emph{$i \neq k$ \text{ and } $j \neq l$}: In this case,
$\# \{ i,j,k,l\} = 4$, and therefore the leading monomials of
$a_i b_j$ and $a_k b_l$ are coprime.

\textbf{Case} 3.2: \emph{$i \in I_2$ and $k \in I_4$:}
In this case, $i \neq k$, and $i \neq l$ because $l \not\in I_2$,

\textbf{Case} 3.2.1: \emph{$j = k$:}
In this case, $\# \{i,j,l\} = 3$.

\textbf{Case} 3.2.1.1: \emph{$\alpha_j \le \beta_j$}:
Then $\LM(f) = \LM (a_i b_j) = x_i^{\alpha_i} x_j^{\beta_j}$ and
$\LM(g) = \LM (a_j b_l) = x_j^{\alpha_j} x_l^{\beta_l}$, and therefore
$\mono{\mu(f,g)} = x_i^{\alpha_i} x_j^{\beta_j} x_l^{\beta_l}$.
Then
\begin{multline*}
   x_l^{\beta_l} f =
   x_l^{\beta_l}  a_i b_j    
      \conn{x_i^{\alpha_i} x_j^{\beta_j} x_l^{\beta_l}}
           {\{a_i b_j \}}
   b_l a_i b_j         
      \conn{x_i^{\alpha_i} x_j^{\beta_j} x_l^{\beta_l}}
           {\{ a_i b_l \}}
   b_l a_i x_j^{\beta_j}
     \\ = 
   b_l a_i x_j^{\beta_j - \alpha_j} x_j^{\alpha_j} 
      \conn{x_i^{\alpha_i} x_j^{\beta_j} x_l^{\beta_l}}
           {\{ a_i b_l \}}  
   b_l a_i x_j^{\beta_j - \alpha_j}  a_j \\
       \conn{x_i^{\alpha_i} x_j^{\beta_j} x_l^{\beta_l}}
            {\{ a_j b_l \}}   
            b_l x_i^{\alpha_i} x_j^{\beta_j - \alpha_j} a_j
            =
            x_i^{\alpha_i} x_j^{\beta_j - \alpha_j} g
  \end{multline*}
  and therefore since $\{a_i b_j, a_i b_l, a_j b_l\}  \subseteq G$,
   $\frac{\mono{\mu(f,g)}}{\LM(f)} f
    \conn{\mono{\mu(f,g)}}{G}
    \frac{\mono{\mu(f,g)}}{\LM(g)} g$.

\textbf{Case} 3.2.1.2: \emph{$\alpha_j > \beta_j$}:
Then $\LM(f) = \LM (a_i b_j) = x_i^{\alpha_i} x_j^{\beta_j}$ and
$\LM(g) = \LM (a_j b_l) = x_j^{\alpha_j} x_l^{\beta_l}$, and therefore
$\mono{\mu(f,g)} = x_i^{\alpha_i} x_j^{\alpha_j} x_l^{\beta_l}$.
Then
\begin{multline*}
   x_l^{\beta_l} x_j^{\alpha_j - \beta_j} f =
   x_l^{\beta_l} x_j^{\alpha_j - \beta_j} a_i b_j    
      \conn{x_i^{\alpha_i} x_j^{\alpha_j} x_l^{\beta_l}}
           {\{a_i b_j \}}
   b_l x_j^{\alpha_j - \beta_j} a_i b_j         
      \conn{x_i^{\alpha_i} x_j^{\alpha_j} x_l^{\beta_l}}
           {\{ a_i b_l \}}
   b_l x_j^{\alpha_j - \beta_j} a_i x_j^{\beta_j}
     \\ = 
   b_l x_j^{\alpha_j} a_i 
      \conn{x_i^{\alpha_i} x_j^{\alpha_j} x_l^{\beta_l}}
           {\{ a_i b_l \}}  
   b_l a_j a_i 
       \conn{x_i^{\alpha_i} x_j^{\alpha_j} x_l^{\beta_l}}
            {\{ a_j b_l \}}   
            b_l a_j x_i^{\alpha_i}
     =
   x_i^{\alpha_i} g,
  \end{multline*}
  and therefore since $\{a_i b_j, a_i b_l, a_j b_l\}  \subseteq G$,
   $\frac{\mono{\mu(f,g)}}{\LM(f)} f
    \conn{\mono{\mu(f,g)}}{G}
    \frac{\mono{\mu(f,g)}}{\LM(g)} g$.

\textbf{Case} 3.2.2: $j \neq k$:    

\textbf{Case} 3.2.2.1: $j = l$: In this case,
$\# \{i,j,k \} = 3$, $f= a_i b_j$ and $g = a_k b_j$.
     In this case, we can do the same calculations as in Case 3.1.2.

\textbf{Case} 3.2.2.2: $j \neq l$:
     In this case, $\# \{i,j,k,l\} = 4$, and therefore the
     leading monomials of $a_i b_j$ and $a_k b_l$ are coprime.

\textbf{Case} 3.3: \emph{$i \in I_4$ and $k \in I_4$}:
     Then $i = k$ because $|I_4| = 1$.
     Hence $j \neq l$, and therefore $\# \{i,j,l \} = 3$.
     Then $f = a_i b_j$ and $g = a_i b_l$, and therefore
     $\lcm (\LM (f), \LM (g)) = x_i^{\alpha_i} x_j^{\beta_j} x_l^{\beta_l}$.
     Now we have
     \[
     x_l^{\beta_l} a_i b_j
     \conn{x_i^{\alpha_i} x_j^{\beta_j} x_l^{\beta_l}}
          { \{a_i b_j\} }
    b_l a_i b_j      
      \conn{x_i^{\alpha_i} x_j^{\beta_j} x_l^{\beta_l}}
           { \{a_i b_l \} }
           b_l a_i x_j^{\beta_j} =
           x_j^{\beta_j} a_i b_l. 
      \]   
   and therefore since $\{a_i b_j, a_i b_l\}  \subseteq G$,
   $\frac{\mono{\mu(f,g)}}{\LM(f)} f
    \conn{\mono{\mu(f,g)}}{G}
    \frac{\mono{\mu(f,g)}}{\LM(g)} g$.          

Now Theorem~\ref{thm:spol} guarantees that $G$ is a Gr\"obner basis.    
\end{proof}  

\begin{thm} \label{thm:uniongr}
  Let $A = \bigtimes_{i=1}^n A_i$ and $B = \bigtimes_{i=1}^n B_i$
  be nonempty finite grids over the field $\ob{K}$, and let
  \[
  \begin{array}{rcl}
    I_1 & := & \{ i \in \ul{n} \mid A_i = B_i \}, \\
    I_2 & := & \{ i \in \ul{n} \mid A_i \subset B_i \}, \\
    I_3 & := & \{ i \in \ul{n} \mid A_i \supset B_i \}, \\
    I_4 & := & \{ i \in \ul{n} \mid A_i \not\subseteq B_i \text{ and }
    B_i \not \subseteq A_i \}.
  \end{array}
  \]
  Then $A \cup B$ is \gr{} if and only if $|I_4| \le 1$.
\end{thm}
\begin{proof}
  For the ``if''-part, we assume that $|I_4| \le 1$.
  Let $\mo{}$ be any admissible monomial ordering. Then
  Lemma~\ref{lem:i4} provides a Gr\"obner basis $G$ for
  $\I (A \cup B)$. We notice that all univariate polynomials
  $c_T (x_i)$ have a dominating monomial,
  and are therefore $(0,\ldots,0)$-lacunary.
  Since all polynomials in $G$ are products of such polynomials,
  \cite[Lemma~3.2(1)]{ASZ:SAPN} yields that all polynomials in
  $G$ are $(0,\ldots,0)$-lacunary, which means that they have
  a dominating monomial. Now Theorem~\ref{thm:rigid-dominating}
  yields that $A \union B$ is \gr.

  For the ``only if''-part, we assume that $A \union B$ is \gr.
  Suppose that $|I_4| \ge 2$. Then there are $i,j \in \ul{n}$
  with $i < j$ such that $A_i \not\subseteq B_i$,
  $B_i \not\subseteq A_i$, $A_j \not\subseteq B_j$
  and $B_j \not\subseteq A_j$.
  Let $\pi : \kn \to \kt$ be defined by $\pi (x_1, \ldots, x_n) :=
  (x_i, x_j)$. Then
  $$\pi (A \union B) = \pi (A) \union \pi (B) =
  (A_i \times A_j) \union (B_i \times B_j) =: U.$$
    By Lemma~\ref{lem:projgr}, we know that $U$ is \gr, and therefore
  by Theorem~\ref{thm:k2}, $U$ is a Cartesian staircase.
  Let $a_1 \in A_i \setminus B_i$,
  $b_1 \in B_i \setminus A_i$,
  $a_2 \in A_j \setminus B_j$ and 
  $b_2 \in B_j \setminus A_j$.
  Then $(a_1, a_2) \in U$, $(b_1, b_2) \in U$,
  $(a_1, b_2) \not\in U$, $(b_1, a_2) \not\in U$. 
  We will see that such a configuration of four points cannot
  exist in $U$. To this end,
  let $D \subseteq \NOZ$ be a staircase, and let 
  $\epsi = (\epsi_1, \epsi_2) : D \to U$ be a Cartesian embedding
  with $\epsi (D) = U$. Let
  $m_1 := \epsi_1^{-1} (a_1)$, $n_1 := \epsi_1^{-1} (b_1)$,
  $m_2 := \epsi_2^{-1} (a_2)$, $n_2 := \epsi_2^{-1} (b_2)$.
  We then have $(m_1, m_2) \in D$ and $(n_1, n_2) \in D$.
  If $m_1 < n_1$, then $(m_1, n_2) \in D$ and thus
  $(a_1, b_2) \in U$, a contradiction.
  If $n_1 < m_1$, then $(n_1, m_2) \in D$ and thus
  $(b_1, a_2) \in U$, a contradiction. This proves $|I_4| \le 1$.
\end{proof}
\begin{exa} \label{exa:noncart}
  By Theorem~\ref{thm:uniongr}, the set $X = \{0\} \times \{0,1\} \times \{0\}
             \union
 \{0,1\} \times \{0\} \times \{1\} = \{000,010,001,101\}$
 is \gr. We notice that $X$ is not a Cartesian staircase:
 suppose $\epsi = (\epsi_1, \epsi_2, \epsi_3)$ is a Cartesian embedding.
 If $\epsi_3^{-1} (0) < \epsi_3^{-1} (1)$, then from
 $101 \in X$, we get $100 \in X$; if
 $\epsi_3^{-1} (1) < \epsi_3^{-1} (0)$, then from $010 \in X$, we
 get $011 \in X$. Thus, $X$ is not a Cartesian staircase.
\end{exa}

\section{Complements of \gr{} sets}
In this section, we will see that \gr ity is preserved by certain
complementations. We need some preparation:
\begin{lem} \label{lem:lagrange1}
  Let $A$ be a finite nonempty subset of the field $\kk$, and
  for $\alpha \in \N_0$, let
  \[
  s (\alpha) := \sum_{a \in A} \frac{1}{c_A' (a)} a^{\alpha}.
  \]
  Then $s (\alpha) = 0$ for $\alpha < |A| - 1$ and
  $s (\alpha) = 1$ for $\alpha = |A| - 1$.
\end{lem}
\begin{proof}
  We start from the observation that for $a \in A$, the
  Lagrange polynomial
  \[
  l_a (x) := \frac{1}{c_A' (a)} \cdot \frac{c_A (x)}{x-a}
  \]
  satisfies $l_a (a) = 1$ and $l_a (b) = 0$ for $b \in
  A \setminus \{a\}$.
  Hence the polynomial
  \[
  f (x) := \sum_{a \in A} a^{\alpha} l_a (x)
  \]
  satisfies $f(a) = a^{\alpha}$ for all $a \in A$.
  We assume that $\alpha \le |A| - 1$. Then
  the polynomials $f(x)$ and $x^{\alpha}$ have the same value
  on $|A|$ points, and are both of degree less than $|A|$.
  This implies that $f(x) = x^{\alpha}$.
  Now the coefficient of $x^{|A| - 1}$ in
  $l_a (x)$ is $\frac{1}{c_A' (a)}$ and thus the coefficient
  of $x^{|A| - 1}$ in $f$ is $$\sum_{a \in A} \frac{1}{c_A' (a)} a^{\alpha}.$$
  Since $f = x^{\alpha}$, this coefficient 
   is
   $0$ if $\alpha < |A|-1$ and $1$ if $\alpha = |A| - 1$.
\end{proof}

\begin{de}
  Let $n \in \N$ and let $A = \bigtimes_{i=1}^n A_i$ be
  a nonempty finite grid over the field $\kk$, and let $f,g \in \kxn$.
  For $\vb{a} = (a_1, \ldots, a_n) \in A$, we define
  \[
  w (\vb{a}) := (\prod_{i=1}^n c_{A_i}' (a_i))^{-1}
  \]
  and 
  \begin{equation} \label{eq:desca}
  \sca{f}{g} := \sum_{\vb{a} \in A} w(\vb{a}) f(\vb{a}) g (\vb{a}).
  \end{equation}
\end{de}

\begin{lem} \label{lem:sca}
  Let $A \subseteq \kn$ be a nonempty finite grid, and let
  $\alpha, \beta \in \NON$.
  Then
  \begin{enumerate}
  \item \label{it:sca1} If there is $i \in \ul{n}$ with $\alpha_i + \beta_i < |A_i| - 1$,
    then $\sca{\mono{\alpha}}{\mono{\beta}} = 0$.
  \item \label{it:sca2} If $\alpha_i + \beta_i = |A_i| - 1$ for
    all $i \in \ul{n}$, then
    $\sca{\mono{\alpha}}{\mono{\beta}} = 1$. 
  \end{enumerate}
\end{lem}
\begin{proof}
  We observe that 
  \begin{equation*}
     \sca{\mono{\alpha}}{\mono{\beta}} =
     \sum_{\vb{a} \in A} \prod_{i=1}^n (c_{A_i}' (a_i))^{-1} a_i^{\alpha_i + \beta_i}
      =
     \prod_{i=1}^n \sum_{a_i \in A_i} (c_{A_i}'(a_i))^{-1} a_i^{\alpha_i + \beta_i}.
  \end{equation*}
  For proving \eqref{it:sca1},
  let $i \in \ul{n}$ be such that $\alpha_i + \beta_i < |A_i| - 1$.
  Then  by Lemma~\ref{lem:lagrange1}
  $$\sum_{a_i \in A_i} (c_{A_i}'(a_i))^{-1} a_i^{\alpha_i + \beta_i} = 0,$$
  which implies  $\sca{\mono{\alpha}}{\mono{\beta}} = 0$.
  
  For proving~\eqref{it:sca2}, we observe that
  when $\alpha_i + \beta_i = |A_i| - 1$, we have
  \begin{equation*}
  \prod_{i=1}^n \sum_{a_i \in A_i} (c_{A_i}'(a_i))^{-1} a_i^{\alpha_i + \beta_i}
  =
     \prod_{i=1}^n \sum_{a_i \in A_i} (c_{A_i}'(a_i))^{-1} a_i^{|A_i| - 1},
  \end{equation*}
  which is equal to $1$ by Lemma~\ref{lem:lagrange1}.
\end{proof}

\begin{lem} \label{lem:turnedstair}
  Let $\kk$ be a field, let $n \in \N$, let $A = \bigtimes_{i=1}^n A_i
  \subseteq \kn$ be
  a nonempty finite grid and let $P \subseteq A$.
  For $i \in \ul{n}$, let $\delta_i := |A_i| - 1$, 
  let $\delta := (\delta_1, \ldots, \delta_n)$, and let
  $\mo{}$ be an admissible monomial ordering.
  Let $S$ be the box-shaped set of monomials defined by 
  \(
     S := \{\mono{\alpha} \mid \alpha \in \NON, \alpha \sqsubseteq \delta \}.
  \)     
  Then for all $\mono{\gamma} \in S$, we have
  \[
      \mono{\gamma} \in \Init_{\mo{}} (\I (P)) \Longleftrightarrow
      \mono{\delta - \gamma} \not\in \Init_{\mo{}} (\I (A \setminus P)).
  \]
\end{lem}
\begin{proof}
  We first prove ``$\Rightarrow$''. Seeking a contradiction,
  we assume that
  $\mono{\gamma} \in \Init_{\mo{}} (\I (P))$ and 
  $\mono{\delta - \gamma} \in \Init_{\mo{}} (\I (A \setminus P))$.
  Then there are $f \in \I (P)$ with $\LT (f) = \mono{\gamma}$
  and $g \in \I (A \setminus P)$ with $\LT (g) = \mono{\delta - \gamma}$.
  We write $f = \mono{\gamma} + \sum_{\alpha \smo{} \gamma} f_{\alpha} \mono{\alpha}$, $g = \mono{\delta - \gamma} + \sum_{\beta \smo{} \delta - \gamma} g_{\beta} \mono{\beta}$ and set $f_\gamma$ and $g_{\delta - \gamma}$ to be $1$. 
  Since $\sca{.}{.}$ is bilinear, we obtain 
  \[
    \sca{f}{g} = \sca{\mono{\gamma}}{\mono{\delta - \gamma}} +
  \sumd{\alpha \mo{} \gamma,\, \beta \mo{} \delta - \gamma}{\alpha \neq \gamma
    \text{ or } \beta \neq \delta - \gamma} f_\alpha g_\beta
  \sca{\mono{\alpha}}{\mono{\beta}}.
  \]
  By~Lemma~\ref{lem:sca}\eqref{it:sca2}, the first summand is
  equal to~$1$.
  We now investigate the other summands. Let
  $\alpha \mo{} \gamma$ and $\beta \mo{} \delta - \gamma$ with
  $\alpha \neq \gamma$ or $\beta \neq \delta - \gamma$.
  Then $\alpha + \beta \smo{} \delta$. Hence there is
  $i \in \ul{n}$ with $\alpha_i + \beta_i < \delta_i$: if there
  were no such $i$, then $\delta \div \alpha + \beta$
  and thus $\delta \mo{} \alpha + \beta$, contradicting
  $\alpha + \beta \smo{} \delta$. Now Lemma~\ref{lem:sca}\eqref{it:sca1}
  yields $\sca{\mono{\alpha}}{\mono{\beta}} = 0$.
  Thus $\sca{f}{g} = 1$.

  However, since $f$ vanishes on $P$ and $g$ vanishes on
  $A \setminus P$,~\eqref{eq:desca} yields $\sca{f}{g} = 0$. 
  This contradiction completes the proof of the ``$\Rightarrow$''-direction.

  For the ``$\Leftarrow$''-direction, we first observe
  that we have already established
  \begin{equation} \label{eq:ips}
     \Init_{\mo{}} (\I(P)) \cap S \subseteq
     \{\gamma \in S \mid \mono{\delta - \gamma} \not\in \Init_{\mo{}}
     (\I (A \setminus P)) \}.
  \end{equation}
  Now    
  $P \subseteq A$ and thus  for all $i \in \N$,
  $c_{A_i}(x_i) \in \I (P)$. Hence
  $\langle x_i^{\delta_i + 1} \mid i \in \ul{n} \rangle \subseteq \Init_{\mo{}} (\I (P))$ and thus
  $\cofil{\mo{}}{\I(P)} \subseteq S$.
  The left hand side of~\eqref{eq:ips} is equal to
  $S \setminus \cofil{\mo{}}{\I (P)}$, and since $|\cofil{\mo{}}{\I(P)}| = |P|$,
  it has $|S| - |P| = |A| - |P| = |A \setminus P|$ elements.
  The right hand side of~\eqref{eq:ips} has
  $|S \setminus \Init_{\mo{}} (\I (A \setminus P))|$ elements.
  Since $\cofil{\mo{}}{\I(A \setminus P)} \subseteq S$,
  we have
  $S \setminus \Init_{\mo{}} (\I (A \setminus P)) =
  \cofil{\mo{}}{\I(A \setminus P)}$. Therefore, the right hand side
  has $|A \setminus P|$ elements, too.
  Hence the inclusion in~\eqref{eq:ips} is an equality.
  Thus every $\gamma \in S$ with $\mono{\delta - \gamma} \not\in
  \Init_{\mo{}} (\I (A \setminus P))$ is an element of
  $\Init_{\mo{}} (\I (P))$, establishing the ``$\Leftarrow$''-direction.
\end{proof}  

\begin{thm} \label{thm:complement}
  Let $n \in \N$, let $A = \bigtimes_{i=1}^n A_i$ be
  a nonempty finite grid over the field $\kk$, and let $P \subseteq A$.
  Then $P$ is \gr{} if and only if $A \setminus P$ is \gr.
\end{thm}
\begin{proof}
  For the ``only if''-direction, we assume that
  $P$ is \gr. For proving that $A \setminus P$ is \gr,
  we fix two admissible monomial orderings
  $\mo{a}$ and $\mo{b}$ and we seek to show that
  $\Init_{\mo{a}} (\I (A \setminus P)) = \Init_{\mo{b}} (\I(A \setminus P))$.
  Let $S := \{\mono{\gamma} \mid \gamma \in \bigtimes_{i \in \ul{n}} [0, |A_i|) \}$.
  Since for every ordering $\mo{}$, we have
  $\{\mono{\gamma} \mid \gamma \in \NON \} \setminus S
    \subseteq \Init_{\mo{}} (\I(A)) \subseteq
  \Init_{\mo{}} (\I(A \setminus P))$, it suffices to
  show $S \cap \Init_{\mo{a}} (\I(A \setminus P)) =
        S \cap \Init_{\mo{b}} (\I(A \setminus P))$.
    Since $P$ is \gr, we have
        $S \cap \Init_{\mo{a}} (\I(P)) = S \cap \Init_{\mo{b}} (\I(P))$.
    Now from~Lemma~\ref{lem:turnedstair}, we obtain
    that 
    then also $S \cap \Init_{\mo{a}} (\I(A \setminus P)) =
              S \cap \Init_{\mo{b}} (\I(A \setminus P))$.
              This completes the proof of the ``only if'' direction.

     For the ``if''-direction, assume that $A \setminus P$ is \gr. By the implication that
     we have already proved, then also $A \setminus (A \setminus P)$ is
     \gr, and thus $P$ is \gr.
 \end{proof}    

\section{\gr{} sets in higher dimensions} \label{sec:n}
In this section, we will see that we can often infer \gr ity of a finite
set in $\kn$ from
the shape of its maximal subgrids.
For this purpose, we first investigate \emph{covers} of finite sets:
\begin{de}
  Let $P$ be a subset of $\kn$. A sequence $C = (C_1, \ldots, C_n)$
  of subsets of $\kk$
  is a \emph{cover} of $P$ if
  for each $(p_1, \ldots, p_n) \in P$, there exists
  $i \in \ul{n}$ such that $p_i \in C_i$.
  The sequence $C$ is \emph{coordinatewise finite} if all $C_i$ are finite.
  The \emph{set of elements covered by $C$}
  is defined by
  \[
  S (C_1, \ldots, C_n) := \{ (x_1, \ldots, x_n) \in \kn
  \mid \exists i \in \ul{n} : x_i \in C_i \}.
  \]
  
\end{de}
For example, $(\emptyset, A_2, \emptyset, \ldots, \emptyset)$
is a cover of $\bigtimes_{i=1}^n A_i$, and 
\[
S (\kk \setminus A_1, \ldots, \kk \setminus A_n) =
\kk^n \setminus \bigtimes_{i=1}^n A_i.
\]
We order sequences of subsets by
$(C_1, \ldots, C_n) \le (D_1, \ldots, D_n)$ if for all
$i \in \ul{n}$, we have $C_i \subseteq D_i$. It is clear that
if $(C_1, \ldots, C_n) \le (D_1, \ldots, D_n)$, then
$S(C_1, \ldots, C_n) \subseteq S(D_1, \ldots, D_n)$.
We say that a cover $C$ of $P$ is \emph{minimal} if
for all covers $D$ of $P$ with $D \le C$, we have $D=C$.
We note that if $(C_1, \ldots, C_n)$ and $(D_1, \ldots, D_n)$ are
covers of $P$, then $(C_1 \cap D_1, C_2 \cup D_2, C_3 \cup D_3, \ldots
C_n \cup D_n)$ is also a cover.
Furthermore, for every $i \in \ul{n}$,
$(\emptyset, \ldots, \emptyset, \proj{i}{} (P), \emptyset, \ldots,
\emptyset)$ is a minimal cover of $P$. From the last two observations,
we see that for every minimal cover $(C_1, \ldots, C_n)$ of $P$, we
have $(C_1, \ldots, C_n) \le (\proj{1}{} (P), \ldots, \proj{n}{} (P))$.
Hence a finite set $P$ has only finitely many minimal covers.
\begin{lem} \label{lem:intcover}
    Let $P$ be a finite subset of $\kn$. Then
    \[
    P = \bigcap \{ S (C) \mid C \text{ is a minimal cover of } P \}.
    \]
\end{lem}
\begin{proof}
  Let $A_i := \pi_i (P)$ be the projection of $P$ to the $i$th coordinate.
  Then
  \[
  P = S(A_1, \emptyset, \ldots, \emptyset) \cap \cdots
      \cap S(\emptyset, \ldots, \emptyset, A_n)
      \cap \bigcap_{(a_1, \ldots, a_n) \in
        (\bigtimes_{i=1}^n A_i) \setminus P}
      S (A_1 \setminus \{a_1\}, \ldots, A_n \setminus \{a_n\}).
      \]
  Replacing every cover $C$ in the
  intersection by a minimal cover $C'$ of $P$ with $C' \le C$, we obtain
  a set $\mathcal{C}$ of minimal covers such that
  $P = \bigcap \{ S(C) \mid C \in \mathcal{C} \}$.
  Let $\mathcal{M}$ be the set of all minimal covers of $P$.
  Then $\mathcal{C} \subseteq \mathcal{M}$ and since
  $P \subseteq S(C)$ for all $C \in \mathcal{M}$,
  we have $P = \bigcap \{ S(C) \mid C \in \mathcal{M} \}$.
\end{proof}

\begin{thm} \label{thm:mincover}
  Let $P$ be a finite subset of $\kn$, and let
  $\mathcal{M}$ be the set of all
   minimal covers of $P$.
   We assume that for all $C,D \in \mathcal{M}$,
  we have
  \begin{equation} \label{eq:ass1}
  \# \{i \in \ul{n} \mid C_i \not\subseteq D_i
  \text{ and } D_i \not\subseteq C_i \} \le 1.
  \end{equation}
  Then $P$ is \gr{}.
\end{thm}
\begin{proof}
  With each cover $C = (C_1, \ldots, C_n) \in \mathcal{M}$, we associate a polynomial
  \[
    p_C (x_1, \ldots, x_n) := \prod_{i \in \ul{n}} c_{C_i} (x_i)
    = \prod_{i \in \ul{n}} \prod_{a \in C_i} (x_i - a),
    \]
  and we set $G := \{p_C \mid C \in \mathcal{M} \}$.  
  It is easy to see that the set of zeros of $p_C$, $\V(p_C)$,
  satisfies
  \[
      \V(p_C) = S (C_1, \ldots, C_n),
   \]
   and therefore
   \(
   P = \V (G).
   \)
  For $i \in \ul{n}$, let $q_i$ be the polynomial
  $c_{\proj{i}{} (P)} (x_i) = \prod_{a \in \proj{i}{} (P)} (x_i - a)$.
  Then $c_{\proj{i}{} (P)} (x_i)$ is the polynomial associated
  with the cover
  $(\emptyset, \ldots, \emptyset, \proj{i}{} (P), \emptyset, \ldots, \emptyset)$
  (with $\proj{i}{} (P)$ at place $i$), and thus
  $\{q_1, \ldots, q_n\} \subseteq G$.
  We know that for $X := \bigtimes_{i = 1}^n \proj{i}{} (P)$,
  we have $\I(X) = \langle q_1, \ldots, q_n \rangle$.
  Hence we have $\I(P) = \I (X \cap P) =
  \I (X \cap \V(G))$. By Clark's Finitesatz \cite[Theorem~7]{Cl:TCNR}, this is equal to
  $\I(X) + \langle G \rangle =
  \langle q_1, \ldots, q_n \rangle + \langle G \rangle =
  \langle G \rangle$.
  Hence
  \[
  \I(P) = \langle G \rangle.
  \]
  We observe that all polynomials $p \in G$ are $(0,\ldots,0)$-lacunary
  by  \cite[Lemma~3.2(1)]{ASZ:SAPN}. Thus each $p$ has a dominating
  monomial.
  We choose an admissible monomial ordering $\mo{}$ and we  
  show that $G$ is a
  Gr\"obner basis of $\I(P)$ with respect to $\mo{}$
  using Theorem~\ref{thm:spol}.
  To this end, let $U, V \in \mathcal{M}$.
  Then 
  \[
  p_U = \prod_{i=1}^n c_{U_i} (x_i) \text{ and }
  p_V = \prod_{i=1}^n c_{V_i} (x_i).
  \]
  Let
  $I_3 := \{ i \in \ul{n}  \mid  U_i \not\subseteq V_i \text{ and } V_i \not\subseteq U_i \}$.
  From the assumption~\eqref{eq:ass1} we know that
  $|I_3| \le 1$. If for all $i \in I_3$, we have
  $|U_i| \le |V_i|$ (this means if $I_3$ is empty or for its only element
  $i_3$ the property $|U_{i_3}| \le |V_{i_3}|$ holds),
  then
  we set
  \[
  (A_1, \ldots, A_n) := (U_1, \ldots, U_n), \,
  (B_1, \ldots, B_n) := (V_1, \ldots, V_n),
  \]
  otherwise
  \[
  (A_1, \ldots, A_n) := (V_1, \ldots, V_n), \,
  (B_1, \ldots, B_n) := (U_1, \ldots, U_n).
  \]
  This is to guarantee that for all $i \in I_3$, we have
  $|A_i| \le |B_i|$.  We let $I_1 := \{ i \in \ul{n} \mid  A_i \subseteq B_i \}$,
  $I_2 := \{ i \in \ul{n} \mid A_i \supset B_i \}$.
    We want to use Theorem~\ref{thm:spol}. The polynomials to be connected
  are
  \[
  l = \prod_{i \in I_1} x_i^{|B_i| - |A_i|} \prod_{i \in I_3} x_i^{|B_i| - |A_i|} \prod_{i=1}^n c_{A_i} (x_i) \text{ and }
  r = \prod_{i \in I_2} x_i^{|A_i| - |B_i|}  \prod_{i=1}^n c_{B_i} (x_i).
  \]
  Let $\mono{\mu} := \prod_{i=1}^n x_i ^{\max (|A_i|, |B_i|)}$. We have
  to show $l \conn{\mono{\mu}}{G} r$. 
  We first consider the case $I_3 = \emptyset$.
  Then using Lemma~\ref{lem:conn}, we obtain
  \begin{multline*}
  l =  \prod_{i \in I_1} x_i^{|B_i| - |A_i|} \prod_{i=1}^n c_{A_i} (x_i)
    \conn{\mono{\mu}}{\{\prod_{i=1}^n c_{A_i} (x_i)\}} \,\,
    \prod_{i \in I_1} \frac{c_{B_i} (x_i)}{c_{A_i} (x_i)} \,
    \prod_{i=1}^n c_{A_i} (x_i)
   \\  =
    \prod_{i \in I_1} c_{B_i} (x_i) \prod_{i \in I_2} c_{A_i} (x_i)
    = \prod_{i \in I_2} \frac{c_{A_i}(x_i)}{c_{B_i}(x_i)}
    \prod_{i=1}^n c_{B_i} (x_i)
    \\ \conn{\mono{\mu}}{\{\prod_{i=1}^n c_{B_i} (x_i)\}} \,\,
    \prod_{i \in I_2} x_i^{|A_i| - |B_i|}  \prod_{i=1}^n c_{B_i} (x_i) = r.
 \end{multline*}

   Now we consider the case that $I_3 = \{i_3\}$. Then
  \begin{multline*}
    l = \prod_{i \in I_1} x_i^{|B_i| - |A_i|} \,x_{i_3}^{|B_{i_3}| - |A_{i_3}|} \,
        \prod_{i=1}^n c_{A_i} (x_i)
        \conn{\mono{\mu}}{\{ \prod_{i=1}^n c_{A_i} (x_i) \}}
        \prod_{i \in I_1} \frac{c_{B_i} (x_i)}{c_{A_i}(x_i)} \cdot x_{i_3}^{|B_{i_3}| - |A_{i_3}|} \cdot
        \prod_{i=1}^n c_{A_i} (x_i) \\
    =  \, x_{i_3}^{|B_{i_3}| - |A_{i_3}|} \, \prod_{i \in I_1} c_{B_i} (x_i)
                               \prod_{i \in I_2} c_{A_i} (x_i)
                                 \cdot  c_{A_{i_3}} (x_{i_3}) \\
    =  \, x_{i_3}^{|B_{i_3}| - |A_{i_3}|} \, \prod_{i \in I_1} c_{B_i} (x_i)
         \prod_{i \in I_2} c_{A_i} (x_i) \cdot
       \frac{c_{A_{i_3}} (x_{i_3})}{c_{A_{i_3} \cap B_{i_3}} (x_{i_3})} \cdot c_{A_{i_3} \cap B_{i_3}} (x_{i_3}).
  \end{multline*}
  Now the sequence $C := (A_i)_{i \in I_2 \cup I_3} \cup (B_i)_{i \in I_1}$
  satisfies $(A_1, \ldots, A_n) \le (C_1, \ldots, C_n)$. Thus
  $C$ is a cover of $P$.
  Similarly, the sequence $D := (A_i)_{i \in I_2} \cup (B_i)_{i \in I_1 \cup I_3}$
  satisfies $(B_1, \ldots, B_n) \le (D_1, \ldots, D_n)$.
  The sequences $C$ and $D$ differ only in their $i_3$\,th entry.
  Hence $$(E_i)_{i \in \ul{n}} :=
  (C_i \,\cap \, D_i)_{i \in \{i_3\}} \cup  (C_i \union D_i)_{i \in \ul{n} \setminus \{i_3\}}$$
  is also a cover of $P$. This last sequence can be written as
  $(A_i \cap B_i)_{i \in \{i_3\}} \cup  (A_i)_{i \in I_2} \cup (B_i)_{i \in I_1}$.
  Hence there is a minimal cover $(F_1, \ldots, F_n)$ of $P$
  with $(F_1, \ldots, F_n) \le (E_1, \ldots, E_n)$.
  Let $p_F$ be the polynomial associated
  with $(F_1, \ldots, F_n)$. We then have
  \begin{equation} \label{eq:thediv}
    p_F \mid  c_{A_{i_3} \cap B_{i_3}} (x_{i_3})
       \prod_{i \in I_1}
    c_{B_i} (x_i)
    \prod_{i \in I_2} c_{A_i} (x_i).
     \end{equation}
  Therefore,
  \begin{multline*}
      p_F \mid  \, x_{i_3}^{|B_{i_3}| - |A_{i_3}|} \, \prod_{i \in I_1} c_{B_i} (x_i)
                               \prod_{i \in I_2} c_{A_i} (x_i)
                                \cdot \frac{c_{A_{i_3}} (x_{i_3})}{c_{A_{i_3} \cap B_{i_3}} (x_{i_3})} \cdot c_{A_{i_3} \cap B_{i_3}} (x_{i_3})
                 \\  -                        
                \, x_{i_3}^{|B_{i_3}| - |A_{i_3}|} \, \prod_{i \in I_1} c_{B_i} (x_i)
                               \prod_{i \in I_2} c_{A_i} (x_i)
                              \cdot x_{i_3}^{|A_{i_3}| - |A_{i_3} \cap B_{i_3}|} \cdot
                             c_{A_{i_3} \cap B_{i_3}} (x_{i_3}). 
  \end{multline*}
  Furthermore, either this difference is $0$ or the leading monomial of this difference is
  $\smo{} \mono{\mu}$, and therefore 
  \begin{multline*}
    x_{i_3}^{|B_{i_3}| - |A_{i_3}|} \, \prod_{i \in I_1} c_{B_i} (x_i)
                               \prod_{i \in I_2} c_{A_i} (x_i)
                               \cdot
                               \frac{c_{A_{i_3}} (x_{i_3})}{c_{A_{i_3} \cap B_{i_3}} (x_{i_3})} \cdot
                               c_{A_{i_3} \cap B_{i_3}} (x_{i_3})
       \\  \conn{\mono{\mu}}{\{p_F\}}
                 \, x_{i_3}^{|B_{i_3}| - |A_{i_3}|} \, \prod_{i \in I_1} c_{B_i} (x_i)
                               \prod_{i \in I_2} c_{A_i} (x_i) \cdot
                              x_{i_3}^{|A_{i_3}| - |A_{i_3} \cap B_{i_3}|} 
                              \cdot c_{A_{i_3} \cap B_{i_3}} (x_{i_3}).
  \end{multline*}
   The last expression is equal to
   \[
             x_{i_3}^{|B_{i_3}| - |A_{i_3} \cap B_{i_3}|} \prod_{i \in I_1} c_{B_i} (x_i)
                               \prod_{i \in I_2} c_{A_i} (x_i)
                                 \cdot c_{A_{i_3} \cap B_{i_3}} (x_{i_3}).
   \]
   Using~\eqref{eq:thediv} again, we obtain
   \begin{multline*}
             x_{i_3}^{|B_{i_3}| - |A_{i_3} \cap B_{i_3}|} \prod_{i \in I_1} c_{B_i} (x_i)
                               \prod_{i \in I_2} c_{A_i} (x_i)
                                 \cdot c_{A_{i_3} \cap B_{i_3}} (x_{i_3})
    \\ \conn{\mono{\mu}}{\{p_F\}}  \frac{c_{B_{i_3}} (x_{i_3})}{c_{A_{i_3} \cap B_{i_3}}(x_{i_3})} \cdot
          \prod_{i \in I_1} c_{B_i} (x_i)
                               \prod_{i \in I_2} c_{A_i} (x_i)
                                 \cdot c_{A_{i_3} \cap B_{i_3}} (x_{i_3})
      \\  =                          
          \prod_{i \in I_1} c_{B_i} (x_i)
                               \prod_{i \in I_2} c_{A_i} (x_i)
                                \cdot c_{B_{i_3}} (x_{i_3})                           
      \\     =                           
          \prod_{i \in I_2} \frac{c_{A_i}(x_i)}{c_{B_i} (x_i)}
          \prod_{i \in I_1} c_{B_i} (x_i)
                               \prod_{i \in I_2} c_{B_i} (x_i)
                                \cdot  c_{B_{i_3}} (x_{i_3})                           
        \\ \conn{\mono{\mu}}{\{\prod_{i=1}^n c_{B_i} (x_i) \}}
   \prod_{i \in I_2} x_i^{|A_i| - |B_i|}
          \prod_{i \in I_1} c_{B_i} (x_i)
                               \prod_{i \in I_2} c_{B_i} (x_i)
                               \cdot c_{B_{i_3}} (x_{i_3})                                                         = r.
   \end{multline*}
   Now Theorem~\ref{thm:spol} implies that
   $G$ is a Gr\"obner basis of
   $\I(P)$ with respect to $\mo{}$, and thus applying
   the implication \eqref{it:rd3}$\Rightarrow$\eqref{it:rd1} of
   Theorem~\ref{thm:rigid-dominating}, we obtain that
   $P$ is \gr.
\end{proof}
For a finite $P \subseteq \ob{K}^n$ and nonempty sets
$A_1, \ldots, A_n \subseteq \ob{K}$,
we say that $(A_1, \ldots, A_n)$ forms a \emph{maximal subgrid} of
$P$ if $\bigtimes_{i \in \ul{n}} A_i \subseteq P$
and there are no subsets $B_1, \ldots, B_n$ with
$\bigtimes_{i \in \ul{n}} A_i \subset \bigtimes_{i \in \ul{n}} B_i \subseteq P$.
For example, $(\{0,1\}, \{1\}, \{1\})$,
$(\{1\}, \{0,1\}, \{1\})$, $(\{1\}, \{1\}, \{0,1\})$ and 
$(\{0\}, \{0\}, \{0\})$ form all maximal subgrids of $\{ 000,110, 101, 011, 111 \}$. 

\begin{thm} \label{thm:maxgrids}
  Let $P$ be a finite subset of $\kn$. We assume that for all maximal subgrids
  $(A_1, \ldots, A_n)$ and $(B_1, \ldots, B_n)$ of $P$, we
  have
  \[
  \# \{ i \in \ul{n} \mid A_i \not\subseteq B_i \text{ and } B_i \not\subseteq A_i \}
     \le 1.
  \]
  Then $P$ is \gr.
\end{thm}
\begin{proof}
  Since $\emptyset$ is \gr, we may assume that $P \neq \emptyset$.
  Let $V_i := \proj{i}{} (P)$, and let $V := \bigtimes_{i \in \ul{n}} V_i$.
  We use Theorem~\ref{thm:mincover} to show that
  $V \setminus P$ is \gr. To this end, let
  $(C_1, \ldots, C_n)$ and $(D_1, \ldots, D_n)$ be minimal covers
  of $V \setminus P$. In the case that there is $i \in \ul{n}$ with
  $C_i = V_i$, minimality yields that $C_j = \emptyset$ for
  all $j \in \ul{n} \setminus \{i\}$. Hence the assumption of
  Theorem~\ref{thm:mincover} claiming that there is at most one $k \in \ul{n}$
  with
  $C_k \not\subseteq D_k$ and $D_k \not\subseteq C_k$ is satisfied.
  Similarly, this assumption is also fulfilled when there is $i \in \ul{n}$
  with $D_i = V_i$. Hence we may assume that
  $C_i \subset V_i$ and $D_i \subset V_i$ for all $i \in \ul{n}$.
  Since $C$ and $D$ are  minimal covers of $V \setminus P$,
  $(V_1 \setminus C_1, \ldots, V_n \setminus C_n)$ and
  $(V_1 \setminus D_1, \ldots, V_n \setminus D_n)$ form maximal subgrids
  of $P$ because any enlargement of these grids would provide
  a strictly smaller cover of $V \setminus P$, contradicting minimality.
  By the assumption on pairs of maximal subgrids, there is an $j \in \ul{n}$ such that
  for all $i \in \ul{n} \setminus \{j\}$, we have
  $V_i \setminus C_i \subseteq V_i \setminus D_i$ or
  $V_i \setminus D_i \subseteq V_i \setminus C_i$.
  In the first case, $D_i \subseteq C_i$ and in the second case $C_i \subseteq D_i$.
  Thus the minimal covers satisfy the assumption of Theorem~\ref{thm:mincover} and
  hence this theorem yields that $V \setminus P$ is \gr. By
  Theorem~\ref{thm:complement}, then also $P = V \setminus (V \setminus P)$ is \gr.
\end{proof}

\begin{cor} \label{cor:max2}
   Let $P$ be a finite subset of $\kn$. We assume that for all maximal subgrids
   $(A_1, \ldots, A_n)$ and $(B_1, \ldots, B_n)$ the set
   $(\bigtimes_{i \in \ul{n}} A_i) \union (\bigtimes_{i \in \ul{n}} B_i)$
   is \gr. Then $P$ is \gr.
\end{cor}
\begin{proof}
  We use Theorem~\ref{thm:maxgrids}. To show that the assumptions of this theorem are fulfilled,
  let $(A_1, \ldots, A_n)$ and $(B_1, \ldots, B_n)$ be maximal subgrids of $P$.
  Then by assumption, $(\bigtimes_{i \in \ul{n}} A_i) \union (\bigtimes_{i \in \ul{n}} B_i)$
  is \gr. Theorem~\ref{thm:uniongr} yields that there is at most one $j \in \ul{n}$
  with $A_j \not\subseteq B_j$ and $B_j \not\subseteq A_j$.
  Hence by  Theorem~\ref{thm:maxgrids}, $P$ is \gr.
\end{proof}
The converse is not true:
\begin{exa} \label{exa:noconv}
  Let
  \[
    R:=\{0\}\times\{0,1\}\times\{0\},\qquad
    S:=\{0,1\}\times\{0\}\times\{1\},
  \]
  and let $X:=R\cup S$. By Theorem~\ref{thm:uniongr}, $X$ is
  Gröbner-rigid, because $R$ and $S$ are incomparable in exactly one
  coordinate. By Lemma~\ref{lem:prod}, $X \times X$ is \gr.
  Since both $R$ and $S$ are maximal subgrids of $X$,
  $R \times R$ and $S \times S$ are maximal subgrids of $X \times X$.
  From Theorem~\ref{thm:uniongr}, we obtain that $(R \times R) \cup
  (S \times S)$ is not \gr.
\end{exa}
   However, the converse of Corollary~\ref{cor:max2} is true for $n=2$:
A finite \gr{} subset of $\kt$ is a Cartesian staircase, and
every maximal box contained in a staircase $S \subseteq \NOZ$
is of the form $[0, a) \times [0, b)$ with $a,b \in \N$.
    Thus the coordinate sets of any two
    maximal subgrids are comparable in both coordinates.
    Hence for every pair of maximal subgrids, the set $I_4$ from
Theorem~\ref{thm:uniongr} is empty. Therefore the union of every
pair of maximal subgrids is Gröbner-rigid.

\section*{Acknowledgements}
The first author listed would like to thank Pete\ L.\ Clark
for sharing \cite{Cl:ATCW}.
The  criterion $|I_4|\leq 1$ in Theorem~\ref{thm:uniongr}
that also appears in Theorem~\ref{thm:maxgrids}
was conjectured on the 
basis of computer experiments carried out in \textsc{Mathematica}
\cite{WR:MV14}. 
 \section*{Declaration of generative AI and AI-assisted technologies in the manuscript preparation process.} 
OpenAI's \textsc{ChatGPT}, using the model GPT-5.6 Terra
(accessed via ChatGPT in 2026), was used
interactively during the research and preparation of
this article.
It supplied and
discussed counterexamples showing that the existence of a common
reduced Gröbner basis does not imply term-order invariance of initial
ideals; this helped motivate the present notion of Gröbner-rigidity.
It assisted with examples and terminology concerning Cartesian
staircases, and the checking of preliminary formulations and proofs.
The authors supplied the research questions, definitions, conjectures,
and proposed proof directions; typical prompts concerned examples and
counterexamples for unions of Cartesian grids and the checking of
preliminary proof strategies. ChatGPT assisted with exploratory
examples, terminology, and with preliminary proof
ideas relevant to Theorems~\ref{thm:scgr}, \ref{thm:k2}, and
\ref{thm:maxgrids} and Lemmas~\ref{lem:lagrange1}, \ref{lem:sca}, and
\ref{lem:turnedstair}. All final results, proofs, computations, and
the exposition were independently verified and finalized by the authors,
who take full responsibility for the paper.
\def\cprime{$'$} \providecommand*{\url}[1]{\texttt{\detokenize{#1}}}
  \ifx\SetBibliographyCyrillicFontfamily\undefined\def\SetBibliographyCyrillicFontfamily{\relax}\fi
  \def\Cyr#1{\bgroup\SetBibliographyCyrillicFontfamily\fontencoding{T2A}\selectfont{#1}\egroup}
  \def\Palatalization#1{\bgroup\fontencoding{T1}\selectfont\v{#1}\egroup}

\end{document}